\documentclass[11pt,a4paper]{amsart}
\usepackage[T1]{fontenc}
\usepackage{lmodern,amsmath,amssymb,mathtools}
\usepackage[margin=30mm]{geometry}
\usepackage[colorlinks=true,linkcolor=black,citecolor=black,urlcolor=blue]{hyperref}
\usepackage{microtype}
\hypersetup{pdftitle={On the Aleksandrov problem in finite-dimensional Banach spaces},pdfauthor={Junxiang Qi, Qi Liu and Yongjin Li}}
\newtheorem{theorem}{Theorem}[section]
\newtheorem{lemma}[theorem]{Lemma}

\theoremstyle{remark}

\newcommand{\R}{\mathbb R}
\newcommand{\Z}{\mathbb Z}
\newcommand{\Q}{\mathbb Q}
\newcommand{\T}{\mathbb T}
\newcommand{\M}{\mathcal M}
\newcommand{\norm}[1]{\left\|#1\right\|}
\newcommand{\conv}{\operatorname{conv}}
\newcommand{\dist}{\operatorname{dist}}

\newcommand{\inte}{\operatorname{int}}
\DeclareMathOperator{\sgn}{sgn}
\allowdisplaybreaks[2]
\numberwithin{equation}{section}
\title[The Aleksandrov problem in Banach spaces]{On the Aleksandrov problem in finite-dimensional Banach spaces}
\author{Junxiang Qi}
\address{School of Mathematics and Statistics, Anqing Normal University, Anqing, Anhui 246133, China}
\email{y25060009@stu.aqnu.edu.cn}
\author{Qi Liu}
\address{School of Mathematics and Statistics, Anqing Normal University, Anqing, Anhui 246133, China}
\email{liuq67@aqnu.edu.cn}
\author{Yongjin Li}
\address{School of Mathematics, Sun Yat-sen University, Guangzhou 510275, P. R. China}
\email{stslyj@mail.sysu.eud.cn}
\thanks{Corresponding author: Qi Liu.}
\begin{document}
\begin{abstract}
We prove that a real two-dimensional Banach space has the Beckman--Quarles property if and only if its unit ball is not a parallelogram. This answers the question left open by Geh\'er in 2015. In finite dimensions we obtain a characterization of this property by finite unit distance configurations and relative density of the ranges of unit distance preserving mappings. Finite unit distance configurations distinguish equal-dimensional spaces when one has the property. In strictly convex spaces the property is equivalent to the nonexistence of such a mapping with bounded range. We prove that every strictly convex three-dimensional space without a five-point equilateral set, in particular every real $\ell_p^3$ with $1<p<\infty$, has the property. We also construct real analytic, positively curved norms in dimension $d\ge4$ admitting a unit distance preserving retraction onto an $m$-point equilateral set for every $2d\le m\le2^{d-1}+1$.
\end{abstract}
\maketitle

\section{Introduction}
How much of the metric of a normed space is determined by its distances of one fixed length? In a Euclidean space of dimension at least two, preserving just the distance one forces preservation of all distances. For a general norm, however, the shape of the unit ball can allow quite different behaviour. We study this question without imposing any regularity on the mapping.

Throughout the paper all Banach spaces are real. The closed unit ball and the unit sphere of a space $X$ are denoted by $B_X$ and $S_X$, respectively. A mapping $f:X\to Y$ is said to preserve unit distance if
\begin{equation}\label{unit}
 \norm{x-y}_X=1\quad\Longrightarrow\quad\norm{f(x)-f(y)}_Y=1
 \qquad(x,y\in X).
\end{equation}
No continuity, injectivity or surjectivity is included in this definition. We say that $X$ has the Beckman--Quarles property (abbreviated to BQ) if every mapping of $X$ into itself satisfying \eqref{unit} is an isometry.

Beckman and Quarles \cite{BQ} proved that every finite-dimensional Euclidean space of dimension at least two has BQ. The question of determining the finite-dimensional real normed spaces with this property is usually referred to as the Aleksandrov problem; see Aleksandrov \cite{Aleks1,Aleks2} and the formulation in Geh\'er \cite{Geher}. It is important here that preservation of distance is required in only one direction. Results for bijections preserving distances in both directions, or for mappings preserving several distances, do not in general answer this question (see \cite{RS}).

For two-dimensional spaces, Tyszka \cite{Tyszka} considered strictly convex norms, and Ling \cite{Ling} gave a non-strictly convex example. Geh\'er \cite[Theorem 1 and Lemma 1]{Geher} showed that the property holds when the unit sphere contains no segment of norm length greater than one, and explicitly left the remaining class of norms open. Our first theorem gives the complete two-dimensional classification, including mappings between two different spaces. The essential point is that even when the third vertex of an equilateral triangle is not uniquely determined on a prescribed side, one can still recover a constant increment on a triangular lattice. No continuity of the mapping is used.

We next characterize BQ in terms of finite configurations of unit distances, halfspaces, and relative density. The characterization also gives a means of comparing finite-dimensional spaces by their finite unit distance configurations. In the strictly convex case we reduce the general problem to mappings with bounded range. A further application of this reduction is the three-dimensional theorem in Section 4. Its proof uses the geometry of equilateral tetrahedra and a mod-two degree argument, which is needed because the sets of equilateral completions need not be discrete.

An elementary obstruction is a one-dimensional $M$-summand, that is, an isometric decomposition $X=W\oplus_\infty\R$. The mapping $(w,t)\mapsto(w,\lfloor t\rfloor)$ preserves unit distance but is not injective. Indeed, gaps of length one in the real variable remain one, while gaps at most one remain at most one. In particular, BQ fails in dimension one and in a plane with a parallelogram as its unit ball. In Section 5 we show that absence of this decomposition does not suffice for BQ if $d\ge4$, even among norms that are real analytic off zero and have positively curved unit spheres. The construction uses the recent work of Alon, Buci\'c and Davies \cite{ABD} and a perturbation preserving prescribed unit vectors.

\subsection*{Methodology}
The research is based on geometric properties of the unit ball and unit sphere, compactness in spaces of mappings, duality, and finite-dimensional topological arguments. The central arguments for Sections 2--5 were developed from the authors' earlier manuscript. OpenAI's ChatGPT (GPT-6.2 in the present revision) assisted in developing parts of the mathematical proofs and in revising the manuscript, checking the proofs and examining related literature. In particular, AI assistance was used in formulating the finite-configuration comparison theorem, reorganising the compactness argument of Lemma \ref{finite} and the additive-subgroup argument of Lemma \ref{arc}, clarifying the reduction in Section 3 and the exposition of the degree arguments in Section 4, and comparing the results of Sections 4 and 5 with recent work on equilateral sets and unit distances. It also assisted with drafting and revision of the exposition and bibliographic checks. The authors have checked the degree arguments in Theorem \ref{annulus} and Lemma \ref{weight}; the final exposition makes explicit the face parametrization, the compact homotopy, the selected fibre degree and the action on the degree vectors. All mathematical conclusions are supported by theoretical proofs in the manuscript, rather than numerical experiments, computer algebra or formal proof verification. No computational data or code are required to verify the proofs. The authors retain responsibility for the results, arguments, and references.

\medskip
We use $B$ and $S$ for $B_X$ and $S_X$ when there is no danger of confusion. A finite graph is said to be realizable in $X$ if its vertices can be assigned points of $X$ so that adjacent vertices have distance one. Nonadjacent vertices need not be assigned distinct points. This is a weaker requirement than an induced unit distance representation. A set $A\subset X$ is relatively dense if $X=A+sB$ for some $s>0$. An equilateral set is a set of distinct points all of whose mutual distances are equal; $e(X)$ denotes the greatest cardinality of such a set in a finite-dimensional $X$.

We record two elementary facts which will be used repeatedly. If $\dim X\ge2$, then
\[
 \underbrace{S_X+\cdots+S_X}_{m}=mB_X\qquad(m\in\Z,\ m\ge2).
\]
For $m=2$ this follows by applying connectedness of $S_X$ to the function $u\mapsto\|z-u\|$ at the two points $\pm z/\|z\|$ when $0<\|z\|\le2$; the case $z=0$ is immediate. Induction follows by subtracting a unit vector in the direction of $z$ (an arbitrary unit vector when $z=0$). Consequently, every mapping satisfying \eqref{unit} satisfies
\begin{equation}\label{coarse}
\begin{split}
 \norm{x-y}_X\le m&\quad\Longrightarrow\quad\norm{f(x)-f(y)}_Y\le m
 \quad(m\in\Z,\ m\ge2),\\
 \norm{f(x)-f(y)}_Y&\le\norm{x-y}_X+2.
\end{split}
\end{equation}
The latter estimate follows by choosing $m=\max(2,\lceil\|x-y\|\rceil)$.

For $\dim X\ge2$ and $\dim Y<\infty$, denote by $\M(X,Y)$ the set of mappings satisfying \eqref{unit} and $f(0)=0$. This is a closed subset of the compact product
\[
 \prod_{x\in X}(\|x\|+2)B_Y
\]
and hence is compact in the topology of pointwise convergence. Equivalently, after dividing each coordinate by $\|x\|+2$, this product is the weak-star compact unit ball of $\ell_\infty(X;Y)=\ell_1(X;Y^*)^*$, since $Y$ is finite dimensional. On this bounded ball the weak-star topology is the topology of pointwise convergence, by approximation of elements of $\ell_1(X;Y^*)$ by finitely supported families. All closures of sets of mappings below refer to pointwise convergence.

\begin{lemma}\label{finite}
Let $F\subset X$ be finite with $0\in F$, and let $U$ be open in $Y^F$. If $(g(x))_{x\in F}\in U$ for all $g\in\M(X,Y)$, there exists a finite connected graph in $X$ containing $F$ among its vertices, with all edges of length one, such that every realization $(p_x)$ in $Y$ with $p_0=0$ satisfies $(p_x)_{x\in F}\in U$.
\end{lemma}
\begin{proof}
To allow arbitrary finite realizations without imposing preliminary bounds, identify $Y$ with the interior of its closed unit ball by the homeomorphism
\[
 j(y)=\frac{y}{1+\|y\|}.
\]
Let $C$ be the closure in $B_Y\times B_Y$ of the set of pairs $(j(a),j(b))$ with $\|a-b\|=1$. If either coordinate of a pair in $C$ belongs to the interior of $B_Y$, then both do and their inverse images under $j$ have distance one. Indeed, boundedness of one of the original coordinates implies boundedness of the other.

In the compact product $B_Y^X$, impose the closed conditions $p_0=0$, $(p_x,p_z)\in C$ whenever $\|x-z\|=1$, and $(p_x)_{x\in F}\notin j^F(U)$. Here $j^F(U)$ is open in $B_Y^F$. These conditions have empty intersection. In fact, any point satisfying the first two conditions has every coordinate in the interior of $B_Y$: each point of $X$ can be reached from zero by a finite chain of unit edges. Thus $x\mapsto j^{-1}(p_x)$ belongs to $\M(X,Y)$, contradicting the last condition.

By the finite intersection property, finitely many of the unit distance conditions suffice for the same contradiction. Take the graph of the corresponding edges, include $F$ and zero, and join its components by finitely many unit edges in $X$. For a realization fixing zero and violating the assertion, apply $j$ to its coordinates and fill the other coordinates of the product arbitrarily. This would satisfy the selected finite family, an impossibility. No bound on the length of the joining chains is needed.
\end{proof}

We shall also use a simple local consequence of Brouwer's fixed point theorem. If a continuous mapping between finite-dimensional spaces of equal dimension is differentiable at a point with invertible derivative, the image of every neighbourhood of the point contains a neighbourhood of its image. For the version needed here, translate the point and its image to zero and compose with the inverse derivative. The resulting mapping has the form $z+e(z)$, where $\|e(z)\|\le\|z\|/2$ near zero. For each sufficiently small $\rho>0$ and $\|y\|\le\rho/2$, the mapping $z\mapsto y-e(z)$ takes the closed ball of radius $\rho$ into itself. Its fixed point solves $z+e(z)=y$. Notice that only the auxiliary continuous mapping, not a unit distance preserving mapping, is involved.

\section{The two-dimensional case}
\begin{theorem}\label{plane}
Let $X$ and $Y$ be two-dimensional Banach spaces. If $B_Y$ is not a parallelogram, every mapping $f:X\to Y$ preserving unit distance is a surjective affine isometry. In particular, a two-dimensional Banach space $X$ has BQ if and only if $B_X$ is not a parallelogram.
\end{theorem}
We need some facts about the geometry of a normed plane. A unit vector $e$ will be called exceptional if a segment of $S$ parallel to $e$ has norm length greater than one. Denote by $E$ the set of all such vectors, with both signs included. For $e\in S$ put
\[
 C(e)=S\cap(e+S).
\]
These are the possible third vertices of a unit equilateral triangle with vertices $0$ and $e$. The geometric facts in the following two lemmas are related to Brass \cite{Brass}, Geh\'er \cite{Geher} and Swanepoel \cite{SwanSurvey}. We give the details needed later.

\begin{lemma}\label{completion}
On each open side of $\R e$, the set $C(e)$ is a point or a closed segment. It is a point on each side precisely when $e\notin E$. If $B$ is not a parallelogram, no four points in $X$ are pairwise at distance one.
\end{lemma}
\begin{proof}
Choose coordinates with $e=(1,0)$ and horizontal supporting lines at heights $\pm1$. Write the horizontal section of $B$ at height $t$ as $[l(t),r(t)]\times\{t\}$. Its width $w=r-l$ is even, continuous and concave, and $w(0)=2$. At a height $0<t<1$, a completion exists exactly when $w(t)=1$, and is then the right endpoint. If $w(1)<1$, concavity gives precisely one such height. If $w(1)\ge1$, then $w(t)>1$ for $0<t<1$ and the completions form the segment $[l(1)+1,r(1)]\times\{1\}$. The lower completions are obtained by $z\mapsto e-z$.

If $w(1)=2$, the upper and lower segments span a parallelogram whose section at height zero has endpoints $\pm e$. After a shear it is the square $[-1,1]^2$. Any point of $B$ outside it, joined to a suitable corner on the opposite supporting line, would enlarge the section at height zero. Thus $B$ is the parallelogram.

Suppose now that $B$ is not a parallelogram. If $w(1)\ge1$, completions on the same side have mutual distances at most $w(1)-1<1$; completions on opposite sides have distance at least two. If $w(1)<1$ the completions are $z$ and $e-z$. If their distance were one, the unit vectors $e$ and $2z-e$ would have midpoint $z\in S$. A supporting functional at $z$ would put their entire segment of norm length two on $S$. The preceding parallelogram argument, in the direction $z-e$, excludes this. Hence four pairwise unit-distant points cannot occur.
\end{proof}

\begin{lemma}\label{directions}
There are at most two unoriented exceptional directions. If there are two, one may choose coordinates in which $B\subset[-1,1]^2$, the two positive axial unit vectors are $(1,0)$ and $(0,1)$, and the four coordinate supporting segments have coordinate length greater than one.
\end{lemma}
\begin{proof}
Use norm-one supporting functionals of two nonparallel long segments as coordinates, so that the top and right supporting segments are $[a,b]\times\{1\}$ and $\{1\}\times[c,d]$. Write the positive axial unit vectors as $(U,0)$ and $(0,V)$, where $0<U,V\le1$. Then $b-a>U$ and $d-c>V$. If $U=1$, the top segment contains $(0,1)$ in its relative interior, so $V=1$; the converse is identical.

Suppose both are less than one. Neither interval contains zero. Let $s$ and $t$ be the points of the respective intervals nearest zero, and put $m=|s|>0$, $n=|t|>0$. We have $U<1-m$ and $V<1-n$. The segment joining $(1,t)$ to $-\sgn(t)(s,1)$ intersects the horizontal axis at first coordinate $(1-ts)/(1+n)$. Interchanging the axes gives
\[
 U\ge\frac{1-mn}{1+n},\qquad V\ge\frac{1-mn}{1+m}.
\]
The first inequality implies $m<n$ and the second $n<m$, a contradiction. Thus $U=V=1$. Each axial unit vector belongs to the relative interior of the supporting segment parallel to the other axis. A third exceptional direction is impossible: applying this conclusion to each pair would put its unit vector in the relative interiors of two nonparallel segments of $S$.
\end{proof}

\begin{lemma}\label{different}
Let $B_Y$ be different from a parallelogram and let $f:X\to Y$ satisfy \eqref{unit}, where $X$ and $Y$ are planes. If $u,v,v-u\in S_X$, then $f(x+u+v)\ne f(x)$ for every $x\in X$.
\end{lemma}
\begin{proof}
Fix an orientation of $X$. The set
\[
 \{(a,b):a,b,b-a\in S_X,\ \det(a,b)>0\}
\]
is compact (no collinear pair satisfies the three unit conditions) and connected. Indeed, its projection onto $S_X$ is onto, and each fibre is connected by Lemma \ref{completion}. A separation into compact parts would project to a separation of the circle, since each fibre must belong to one part.

The set of sums $a+b$ of these pairs is connected and centrally symmetric. After interchanging $u,v$, if necessary, it contains $w=u+v$. Since $\|w\|\ge2\|u\|-\|v-u\|=1$, there is a sum $a+b$ with $\|a+b-w\|=1$. If $f(x+w)=f(x)$, the images of $x,x+a,x+b,x+a+b$ would form a four-point unit equilateral set, contrary to Lemma \ref{completion}. This also shows that the two vertices off the common edge of adjacent elementary equilateral triangles have different images.
\end{proof}

For $u,v,v-u\in S_X$, consider the lattice $L=x+\Z u+\Z v$, divided into equilateral triangles by the diagonals parallel to $v-u$. When an image edge has nonexceptional direction, the image of the fourth vertex of two adjacent triangles is determined by the other three. If $P,Q$ are the images on the common edge and $R$ is the known third image, the fourth image is
\begin{equation}\label{reflect}
 P+Q-R.
\end{equation}
This follows from Lemmas \ref{completion} and \ref{different}.

\begin{lemma}\label{lattice}
Under the hypotheses of Lemma \ref{different}, on each lattice $L$ either $f$ agrees with an affine mapping, or there exist $d\in\{u,v,v-u\}$ and $e\in E_Y$ such that
\begin{equation}\label{increment}
 f(p+d)=f(p)+e\qquad(p\in L).
\end{equation}
In either case a direction from the indicated triple has a constant unit increment on $L$.
\end{lemma}
\begin{proof}
If one image triangle has no exceptional edge, \eqref{reflect} applies successively to all adjacent triangles, so that the affine mapping determined by the first triangle agrees with $f$ on the lattice.

Suppose that some image triangle has exactly one exceptional edge. By choosing the origin and the signs of the lattice basis, write the images of $0,d,s$ as $0,e,q$, with $e$ exceptional and the other two image directions nonexceptional. This changes neither the lattice nor its elementary triangles. Applying \eqref{reflect} across the two nonexceptional directions gives the images $e+q$ at $d+s$, $2e$ at $2d$, $q-e$ at $s-d$ and $-e$ at $-d$. Continuing in both directions gives
\[
 f(id)=ie,\qquad f(id+s)=ie+q\qquad(i\in\Z)
\]
in these coordinates. Suppose that a row has images $P+ie$, and write the images on the next row as $P+ie+q_i$. The unit edges give
\[
 q_i\in C_Y(e),\qquad\|e+q_{i+1}-q_i\|=1.
\]
In the coordinates used in Lemma \ref{completion}, the set $C_Y(e)$ consists of two horizontal segments at heights $\pm1$, each of width less than one. The height functional has norm one, and hence consecutive $q_i$ cannot belong to different segments. On the same segment, $q_{i+1}-q_i=\alpha e$ with $|\alpha|<1$, so $|1+\alpha|=1$ implies $\alpha=0$. Thus every successive row has the same increment $e$. The preceding row is treated with $d-s$ in place of $s$. This proves \eqref{increment}.

It remains to consider the case when every image triangle has two exceptional directions. By Lemma \ref{directions} these are the two axial directions $e_1,e_2$. At most one of $e_1+e_2,e_1-e_2$ belongs to $S_Y$, otherwise $B_Y$ would equal the bounding square. One of these vectors, up to sign, is the third direction of every image triangle. Across an exceptional edge from $0$ to $e_1$ the only possible completions with two exceptional directions are $\sigma e_2$ and $e_1-\sigma e_2$, where $\|e_1-\sigma e_2\|=1$ and $\sigma$ is the uniquely determined sign. The case of $e_2$ is the same. Thus \eqref{reflect} applies also across exceptional edges, by Lemma \ref{different}. The mapping on the lattice is affine.
\end{proof}

\begin{lemma}\label{arc}
In a normed plane whose unit ball is not a parallelogram there is an open interval $I$ and continuous one-to-one functions $u(t),v(t),w(t)\in S$ on $I$, with $w(t)=v(t)-u(t)$, such that for every open subinterval $J\subset I$ the additive subgroup generated by all differences $d(t)-d(s)$, $s,t\in J$, $d\in\{u,v,w\}$, is $X$.
\end{lemma}
\begin{proof}
If the sphere contains a long segment, choose coordinates as in Lemma \ref{completion}, or as in Lemma \ref{directions} when there are two exceptional directions. The top segment is $[a,b]\times\{1\}$, where $1<b-a<2$. Take $u(t)=(t,1)$ for $b-1<t<a+1$. Neither $u(t)+(1,0)$ nor $u(t)-(1,0)$ is on the sphere. If a second exceptional direction exists, remove $t=0$ and restrict to a nonempty open interval. No triangle containing $u(t)$ then has an axial vertical edge either: the vectors $u(t)\pm(0,1)$ have, respectively, height two and norm $|t|<1$. Thus any completion of $u(t)$ has three nonexceptional directions. If there is no long segment, choose an arbitrary injectively parametrized open arc, choosing it on a straight segment if one exists.

Let $v(t)$ be the completion with $\det(u(t),v(t))>0$. Since all three directions are nonexceptional, this choice is unique, and continuity follows from compactness and uniqueness. The vectors $u(t)$ and $-u(t)$ are recovered uniquely from $v(t)$ and $w(t)$ on their appropriate sides, so the latter functions are also one-to-one.

Fix a nondegenerate compact interval contained in $J$, small enough that the three arcs can each be parametrized by Euclidean polar angle. The radial parametrization of the unit sphere,
\[
 a(\theta)=\frac{(\cos\theta,\sin\theta)}{\|(\cos\theta,\sin\theta)\|},
\]
is Lipschitz on every bounded angular interval, by equivalence of norms. Each of the three arcs is therefore absolutely continuously parametrized by its own angular variable.

The derivatives of these three parametrizations, where they exist at interior parameters, span $X$. Otherwise some nonzero $\varphi\in X^*$ annihilates all these derivatives. Absolute continuity gives that $\varphi$ is constant on each arc. A nonconstant arc of the unit sphere contained in a level line must lie in a supporting line: any line meeting the interior of the ball meets the sphere in at most two points. Consequently each of the three values $\varphi(u(t)),\varphi(v(t)),\varphi(w(t))$ is either $\|\varphi\|$ or $-\|\varphi\|$. This is incompatible with $w(t)=v(t)-u(t)$.

Choose two independent derivative vectors, at interior parameters $s_0,t_0$ of two of the parametrizations $a,b$ (which may be the same). The continuous mapping
\[
 (s,t)\longmapsto a(s_0+s)-a(s_0)+b(t_0+t)-b(t_0)
\]
has an invertible derivative at zero. Its values belong to the additive subgroup under consideration. By the local consequence of Brouwer's theorem in Section 1, that subgroup contains a neighbourhood of zero. It is therefore all of $X$: each $x\in X$ is an integer multiple of some point of this neighbourhood. In particular, the assertion is about the actual additive subgroup, not merely its linear span or its closure.
\end{proof}

\begin{proof}[Proof of Theorem \ref{plane}]
Subtract $f(0)$ so that $f(0)=0$. If $B_X$ is a parallelogram, $X$ contains a four-point equilateral set, which is impossible in $Y$ by Lemma \ref{completion}. Thus both spaces have nonparallelogram balls.

\smallskip\noindent\textit{Step 1.} There is a linear mapping $A:X\to Y$ such that $f-A$ is bounded and $\|A\|=1$.

For each triple of Lemma \ref{arc}, apply Lemma \ref{lattice} to the lattice through zero. If $d$ has constant increment $p$ on this lattice, then
\begin{equation}\label{uniform}
 \|f(z+nd)-f(z)-np\|\le4\qquad(z\in X,\ n\in\Z).
\end{equation}
Indeed, approximate $z$ by a lattice point within distance two, by rounding its coefficients, and compare at both endpoints using \eqref{coarse}. The same estimate works for translated lattices.

Choose two independent directions $d_1,d_2$ with corresponding increments $p_1,p_2$. This is possible because each of the three functions in Lemma \ref{arc} is one-to-one, and a line through zero meets $S_X$ in two points. Set $Ad_i=p_i$. For any $z$, write $z=n_1d_1+n_2d_2+r$ with $n_i\in\Z$, $\|r\|\le2$. Applying \eqref{uniform} twice gives $\|f(z)-Az\|\le10+2\|A\|$. Dividing the estimate in \eqref{coarse} at $nz,0$ by $n$ shows $\|A\|\le1$. Equality follows from $\|Ad_1\|=1$. On every translated lattice any constant increment in direction $d$ is necessarily $Ad$, by taking large multiples along a row.

\smallskip\noindent\textit{Step 2.} The mapping $A$ is invertible.

Otherwise write $Az=\varphi(z)p$ with $\|\varphi\|=\|p\|=1$. Restrict the parameter interval so that none of its three directions belongs to $\ker\varphi$. For each $t$, one of $u,v,w$ has $|\varphi(d)|=1$, by Lemma \ref{lattice}. No two do: the third value, using $w=v-u$, would be zero or have magnitude two. Thus the six closed sets on the interval corresponding to $\varphi(d(t))=\pm1$ are disjoint and cover it. By connectedness exactly one is nonempty. For that direction and fixed sign, on every translated lattice we have
\[
 f(x+d(t))-f(x)=\pm p\qquad(x\in X).
\]
Every difference $d(t)-d(s)$ is therefore a period of $f$. Continuity and injectivity of this function provide a difference with norm $1/n$ for some positive integer $n$ (apply the intermediate value theorem along a nontrivial subinterval). Its $n$-fold multiple is a unit period, contradicting \eqref{unit}.

\smallskip\noindent\textit{Step 3.} The mapping $f$ is linear.

Since $A$ is invertible, avoid the finite set $A^{-1}(E_Y)$ in all three parametrizations by shrinking the interval. On every translated lattice the exceptional alternative of Lemma \ref{lattice} is now impossible. Hence $f(x+d)-f(x)=Ad$ for all three directions and all $x$. The periods of $f-A$ form an additive subgroup containing the differences in Lemma \ref{arc}; consequently $f=A$. The unit condition proves that $A$ is an isometry, and equal dimensions give surjectivity. The example in Section 1 proves the converse.
\end{proof}

For the James constant $J(X)=\sup_{u,v\in S_X}\min(\|u+v\|,\|u-v\|)$, the theorem is equivalently $\mathrm{BQ}\Longleftrightarrow J(X)<2$ in dimension two. Indeed, if $J(X)=2$, compactness gives $u,v$ with both norms equal to two. Supporting functionals for $u+v$ and $u-v$ take values $(1,1)$ and $(1,-1)$ on $u,v$. Thus $u,v$ are independent and
\[
 \|su+tv\|=\max(|s+t|,|s-t|)=|s|+|t|,
\]
where the reverse bound is the triangle inequality. The ball is a parallelogram; the converse follows in the maximum norm. This is just the usual two-dimensional geometric observation, not a separate new estimate for the James constant.

As a consequence of Theorem \ref{plane} and Lemma \ref{finite}, if two normed planes $X,Y$ are not linearly isometric and $B_Y$ is not a parallelogram, some finite subset of $X$ has no unit distance preserving mapping into $Y$. It follows that the classes of finite realizable graphs distinguish all normed planes, since two nonisometric planes cannot both have parallelogram balls. For URTC balls a related separation result was proved by Aamand et al. \cite[Theorem 2]{Aamand}; here no uniqueness of completion or injectivity of the finite realization is required.

\section{Characterizations in finite dimensions}
Let $2\le d=\dim X<\infty$ and $\M=\M(X,X)$.

\begin{theorem}\label{characterization}
The following conditions are equivalent.
\begin{enumerate}
\item[(i)] $X$ has BQ.
\item[(ii)] There exists a finite connected graph realizable in $X$ having a vertex $o$ and $d+1$ designated neighbours $v_0,\dots,v_d$ such that in every realization $(p_v)$ in $X$,
\[
 p_o\in\inte\conv\{p_{v_0},\dots,p_{v_d}\}.
\]
\item[(iii)] There is no $g\in\M$ whose range lies in a closed halfspace with boundary containing zero.
\item[(iv)] Every unit distance preserving mapping from $X$ into itself has relatively dense range.
\end{enumerate}
In this case every such mapping is a surjective affine isometry.
\end{theorem}

We first prove three lemmas. Let $D$ consist of the derivatives of the norm at smooth points $u\in S$. This is a symmetric norming subset of $S_{X^*}$, by density of smooth points and continuity of the norm. At a smooth point $u$, with derivative $\varphi$, we have
\begin{equation}\label{asymptotic}
 \|tu+w\|=t+\varphi(w)+o(1)\quad(t\to+\infty),
\end{equation}
uniformly for $w$ in bounded sets. This follows directly from differentiability in finite dimensions.

\begin{lemma}\label{periodic}
Suppose that $X$ has no isometric one-dimensional $M$-summand. Let $g:X\to X$ preserve unit distance and satisfy $g(x+h)=g(x)+h$ for $x\in X$ and $h$ in a full-rank lattice $L$. Then $g$ is a translation.
\end{lemma}
\begin{proof}
By periodicity and \eqref{coarse}, $g-\mathrm{id}$ is bounded. For $u,\varphi$ as in \eqref{asymptotic}, choose integers $n_j\to\infty$ and $h_j\in L$ such that $h_j-n_ju\to0$. To do this, take a convergent subsequence of the cosets of $nu$ in the compact space $X/L$, with consecutive index gaps tending to infinity, and take differences.

If $\varphi(y)<\varphi(x)$, then \eqref{asymptotic} gives $\|h_j+y-x\|<n_j$ eventually. Using \eqref{coarse} and the relation on $L$, we obtain $\|h_j+g(y)-g(x)\|\le n_j$. Applying $\varphi$ and letting $j\to\infty$ yields
\begin{equation}\label{monotone}
 \varphi(y)<\varphi(x)\quad\Longrightarrow\quad\varphi(g(y))\le\varphi(g(x)).
\end{equation}
The function $t\mapsto\varphi(g(tu))$ is nondecreasing. Denote its right and left limits by $H_\varphi^+(t)$ and $H_\varphi^-(t)$. By \eqref{monotone}, these are also the limits of $\varphi(g(x))$ as $\varphi(x)$ approaches $t$ from the two respective sides: for $\varphi(x)=t+s$, $s>0$, compare with $(t+s/2)u$ and $(t+2s)u$, and proceed similarly for $s<0$. In particular $\varphi(g(x))$ lies between the two limits at $\varphi(x)$.

Choose a basis $\varphi_1,\dots,\varphi_d$ from $D$ and let $v_1,\dots,v_d$ be its dual basis in $X$. For each $i$ there is an element $\psi=\sum_{j\in I}a_j\varphi_j$ of $D$ with $i\in I$, $|I|\ge2$ and all $a_j\ne0$. Otherwise every member of $D$ is either $\pm\varphi_i$ or vanishes on $v_i$. Since $D$ is norming, this would give
\[
 \|tv_i+w\|=\max(|t|,\|w\|)\qquad(w\in\ker\varphi_i),
\]
the excluded decomposition.

Evaluate $\psi$ on $g(\sum_{j\in I}(t_j+\sgn(a_j)\varepsilon)v_j)$ and let $\varepsilon\downarrow0$. We obtain
\[
 H_\psi^+\left(\sum_{j\in I}a_jt_j\right)
   =\sum_{j\in I}a_jH_{\varphi_j}^{\sgn(a_j)}(t_j).
\]
Subtract the identity when all $t_j=0$. Varying a single coordinate identifies its centred summand with $H_\psi^+(a_jt_j)-H_\psi^+(0)$. Varying two coordinates shows $H_\psi^+(s)-H_\psi^+(0)$ is additive on $\R$. Its difference from $s$ is bounded because $g-\mathrm{id}$ is bounded. It equals $s$ identically. Thus one one-sided limit for each $\varphi_i$ is $t+c_i$; monotonicity gives the same formula for the other. The two bounds in \eqref{monotone} now give $\varphi_i(g(x))=\varphi_i(x)+c_i$ for all $i$. This proves the lemma.
\end{proof}

\begin{lemma}\label{bijective}
Suppose $X$ has no one-dimensional $M$-summand and that $f:X\to X$ is a bijection such that $f$ and $f^{-1}$ preserve unit distance. Then $f$ is an affine isometry.
\end{lemma}
\begin{proof}
Assume $f(0)=0$. By \eqref{coarse} applied in both directions, $f$ maps balls of radius two onto the corresponding balls. Choose a basis $e_1,\dots,e_d$ of extreme points of $B$, possible because their convex hull is $B$. For $h=2e_i$, extremality implies
\[
 (x+2B)\cap(x+2h+2B)=\{x+h\}.
\]
The image intersection is a singleton, necessarily the midpoint of its centres by symmetry. Applying this to consecutive triples gives
\[
 f(x+nh)=f(x)+n(f(x+h)-f(x))\qquad(n\in\Z).
\]
Comparing two base points by \eqref{coarse} and letting $n\to\infty$ shows that the increment is independent of $x$. Define $A(2e_i)=f(2e_i)$ and extend linearly. Then $f-A$ is periodic on the lattice generated by $2e_i$, hence bounded. By \eqref{coarse} in both directions, $|\|f(nx)\|-n\|x\||\le2$; dividing by $n$ shows that $A$ is an isometry, and it is onto in finite equal dimensions. Apply Lemma \ref{periodic} to $A^{-1}f$.
\end{proof}

\begin{lemma}\label{retract}
Suppose $X$ has no one-dimensional $M$-summand. If $r:X\to X$ preserves unit distance, $r^2=r$ and $r(X)$ is relatively dense, then $r=\mathrm{id}$.
\end{lemma}
\begin{proof}
\textit{Step 1.} The difference $r-\mathrm{id}$ is bounded. If $X=r(X)+RB$, then for every $x$ there is a fixed point of $r$ within distance $R$ of $x$. By \eqref{coarse}, $\|r(x)-x\|\le 2R+2=:M$. If $r(z)\ne z$, choose a smooth point $u\in S$ and its derivative $\varphi$ with $a=\varphi(z-r(z))>0$. For each integer $m\ge2$, no point $y$ in the range of $r$ can satisfy
\begin{equation}\label{exclude}
 \|y-z\|<m<\|y-r(z)\|,
\end{equation}
because $r(y)=y$ and \eqref{coarse} applies to $y,z$.

\smallskip\noindent\textit{Step 2.} There is a limit of translates of $r$ which is a translation, with a suitable control on their base points. Choose an extreme point basis $e_1,\dots,e_d$ as in Lemma \ref{bijective}. By \eqref{asymptotic}, for each positive integer $N$ choose an integer $t_N\ge N^2+2$ with
\[
 |\|t_Nu+w\|-t_N-\varphi(w)|\le1/N\quad(\|w\|\le(d+1)N).
\]
Put $Q_N=\{\sum k_ie_i:0\le k_i<N,\ k_i\in\Z\}$. For $b\in Q_N$ set
\[
 A=t_Nu+b,\quad g_{N,b}(x)=r(A+x)-A,\quad
 q_b=\varphi(b)-\lfloor\varphi(b)\rfloor.
\]
For fixed $x$ and $i$, the average over $Q_N$ of the unit vectors $g_{N,b}(x+e_i)-g_{N,b}(x)$ differs from $e_i$ by at most $2M/N$, by telescoping in the $i$th variable. For every $\varepsilon>0$ the proportion of these vectors at distance at least $\varepsilon$ from $e_i$ tends to zero. Indeed, if a subsequence had a positive limiting proportion, compactness of $B$ and of the convex hull of $\{v\in B:\|v-e_i\|\ge\varepsilon\}$ would express $e_i$ as a nontrivial convex combination involving a point of the latter convex hull. This is impossible by extremality.

For each finite set $F\subset X$ and positive integers $k,N_0$ one can therefore choose $N\ge N_0$ and a single $b$ for which all increments at $x\in F$, $i=1,\dots,d$, differ from $e_i$ by less than $1/k$. Direct these choices by inclusion of $F$ and increase of $k,N_0$. In the compact product
\[
 \prod_{x\in X}(x+MB)\ \times [0,1]
\]
take a convergent subnet $(g_{N,b},q_b)\to(g,q)$. The limit preserves unit distance and satisfies $g(x+e_i)=g(x)+e_i$ identically. Lemma \ref{periodic} shows that $g$ is a translation.

\smallskip\noindent\textit{Step 3.} Choose $x$ with $q+\varphi(g(x)-z)=-a/2$, possible for a translation. On the subnet set $y=r(t_Nu+b+x)$ and $m=t_N+\lfloor\varphi(b)\rfloor$. For $w=z$ and $w=r(z)$, the vector $b+g_{N,b}(x)-w$ has norm at most $(d+1)N$ eventually. Also $m\ge t_N-dN-1\to\infty$. The choice of $t_N$ gives
\[
 \|y-w\|-m=q_b+\varphi(g_{N,b}(x)-w)+o(1)
       \longrightarrow q+\varphi(g(x)-w).
\]
For the two values of $w$ the respective limits are $-a/2$ and $a/2$. Thus $y\in r(X)$ satisfies \eqref{exclude} eventually, a contradiction.
\end{proof}

We shall use the following elementary compact semigroup fact. If a nonempty compact Hausdorff semigroup has continuous right translations $h\mapsto hf$, it contains an idempotent (Ellis \cite{Ellis}, with the operation reversed if necessary). Indeed, choose by compactness a minimal nonempty compact subsemigroup $P$. For $p\in P$, $Pp$ is such a subsemigroup, hence $Pp=P$. The nonempty set $\{h\in P:hp=p\}$ is again a compact subsemigroup and thus equals $P$. In particular $p^2=p$. Composition makes $\M$ a compact semigroup of this kind, since a right translation just selects coordinates of a mapping.

\begin{proof}[Proof of Theorem \ref{characterization}]
(i)$\Rightarrow$(ii). An isometric self-mapping fixing zero is onto in finite dimensions: on every compact ball its image equals the ball, since otherwise successive iterates of a missing point have a common positive lower bound on their mutual distances. The Mazur--Ulam theorem gives affinity and thus linearity. Choose a basis $u_1,\dots,u_d$ of unit vectors, and put $u_0=-\sum_{i=1}^d u_i/\|\sum_{i=1}^d u_i\|$. Zero is in the interior of their simplex (they span $X$ and satisfy a strictly positive dependence). This is an open condition on the tuple. Apply Lemma \ref{finite} to $F=\{0,u_0,\dots,u_d\}$ and this open condition; include all edges from zero to the $u_i$. Translation of an arbitrary realization proves (ii).

(ii)$\Rightarrow$(iii). Translate a realization to have root zero, then compose with a mapping as in the negation of (iii). Zero cannot be interior to the convex hull of neighbours lying in the specified halfspace.

(iii)$\Rightarrow$(iv). By (iii), for each $g\in\M$ and $\varphi\in S_{X^*}$ there is $u\in X$ with $\varphi(g(u))>0$. Compactness of $\M\times S_{X^*}$ gives a finite set $F\subset X$ and $\eta>0$ such that $\max_{u\in F}\varphi(g(u))\ge\eta$ for all such pairs. The separation theorem gives
\[
 \eta B_X\subset\conv g(F)\qquad(g\in\M).
\]
Choose an auxiliary Euclidean norm $|\cdot|$ and $\rho>0$ with $\rho B_2\subset\eta B_X$, where $B_2$ is its unit ball. Put $M=\max\{|g(u)|:g\in\M,\ u\in F\}$. Given $f$ preserving unit distance and $y\in X$, suppose $s=|y-f(x)|>M^2/\rho$. Apply the inclusion to $g(u)=f(x+u)-f(x)$ and take its support in the direction $(y-f(x))/s$. Some $u\in F$ then gives
\[
 |y-f(x+u)|^2\le s^2-2s\rho+M^2<s^2-M^2.
\]
After finitely many steps the distance is at most $M^2/\rho$. Equivalence of norms gives relative density.

(iv)$\Rightarrow$(i). A one-dimensional $M$-summand is excluded, since $(w,t)\mapsto(w,\lfloor t\rfloor\bmod 2)$ preserves unit distance and has range in $W\times\{0,1\}$. Here integer parts of gaps at most one differ by at most one, and gaps exactly one give opposite parities. For $f\in\M$, the compact left ideal $\M f$ is also a subsemigroup. An idempotent $hf$ in it equals the identity by (iv) and Lemma \ref{retract}. Then $fh$ is idempotent as well, hence equals the identity. Thus $f$ and $f^{-1}=h$ preserve unit distance. Lemma \ref{bijective} completes the proof. For an arbitrary mapping subtract its value at zero.
\end{proof}

\begin{theorem}\label{comparison}
Let $X,Y$ be finite-dimensional Banach spaces of dimensions at least two, and assume first that $\dim X=\dim Y$. Suppose $X$ has BQ. Then $X$ and $Y$ are linearly isometric if and only if the classes of finite graphs realizable in them coincide. If both spaces have BQ, the assumption of equal dimension may be omitted.
\end{theorem}
\begin{proof}
Suppose that the classes of finite realizable graphs coincide. If $\M(X,Y)$ were empty, Lemma \ref{finite} with $F=\{0\}$ and $U=\varnothing$ would give a finite graph realizable in $X$ but not in $Y$. Thus there are $f\in\M(X,Y)$ and, similarly, $g\in\M(Y,X)$. By BQ, $gf$ is an isometry, so \eqref{coarse} applied to $f$ and $g$ yields
\[
 \|x-y\|_X-2\le\|f(x)-f(y)\|_Y\le\|x-y\|_X+2.
\]
For positive integers $n$, the mappings $x\mapsto f(nx)/n$ are contained in the compact product $\prod_{x\in X}(\|x\|+2)B_Y$. A pointwise cluster point $A$ is an isometric embedding and $A(0)=0$. Here we may take a subnet with $n\to\infty$, or a diagonal subsequence on a countable dense set and extend by the displayed estimates. Its range is closed since $X$ is complete, and open by invariance of domain in equal finite dimensions. It is therefore onto. The Mazur--Ulam theorem makes $A$ linear. If both spaces have BQ but their dimensions are not given to be equal, interchange $X$ and $Y$ in the preceding construction up to the isometric embedding. There are then isometric embeddings in both directions. An isometric embedding of one finite-dimensional space into another implies that the dimension of the former does not exceed that of the latter: otherwise compose the embedding with a linear injection of the latter space into the former, and use invariance of domain to obtain an open set in a proper subspace. Thus the dimensions agree and the preceding argument applies. The converse follows by transporting finite realizations.
\end{proof}

In particular, if two spaces of equal finite dimension, at least one of which has BQ, are not linearly isometric, there is a finite configuration of unit distances in one having no realization in the other. This extends the observation at the end of Section 2 beyond the plane. We do not assert that graph equivalence for arbitrary spaces without BQ determines their linear isometry types.

We now assume that $X$ is strictly convex, and in particular it has no one-dimensional $M$-summand.

\begin{theorem}\label{bounded}
A finite-dimensional strictly convex Banach space of dimension at least two has BQ if and only if no unit distance preserving self-mapping has bounded range.
\end{theorem}

For $z\in X$ write $(T_zf)(x)=f(x+z)-f(z)$ on $\M$. These are commuting homeomorphisms of $\M$ with inverse $T_{-z}$. An orbit closure under these homeomorphisms has an invariant regular Borel probability measure. For completeness, for any finite set $z_1,\dots,z_k$, average a point mass over $T_{\sum j_iz_i}$ for $0\le j_i<N$. A weak-star cluster point as $N\to\infty$ is invariant under each of the indicated translations by telescoping. The Riesz representation theorem, Banach--Alaoglu and the finite intersection property give a measure invariant under all translations. Its support is invariant, and a continuous nonnegative function of integral zero vanishes on its support. This argument applies to compact Hausdorff orbit closures and does not require metrizability.

\begin{lemma}\label{lower}
If for some $M$ one has $\|f(x)-f(y)\|\ge\|x-y\|-M$ for every $f\in\M$ and all $x,y$, then $X$ has BQ.
\end{lemma}
\begin{proof}
An idempotent $r$ satisfies $\|x-r(x)\|\le M$ by applying the bound to $x,r(x)$. Its range is relatively dense, so Lemma \ref{retract} makes it the identity. The compact left ideal argument in Theorem \ref{characterization} then gives the inverse of any $f\in\M$ in $\M$. Apply Lemma \ref{bijective}.
\end{proof}

\begin{lemma}\label{ideal}
There is $r\in\M$ such that, writing $E=r(X)-r(X)$,
\begin{equation}\label{difference}
 \|f(x+h)-f(x)\|\ge\|h\|-2\qquad(h\in E,\ x\in X,\ f\in\M).
\end{equation}
If $E$ is dense in $X$, then $X$ has BQ.
\end{lemma}
\begin{proof}
Choose a minimal nonempty compact left ideal $L$ in $\M$ by nested intersections and $r\in L$. For every $f\in\M$, $\M f r$ is a compact left ideal contained in $L$, hence equals $L$. Thus some $k\in\M$ satisfies $kfr=r$. By \eqref{coarse}, $\|f(a)-f(b)\|\ge\|a-b\|-2$ for $a,b\in r(X)$. For $h=a-b$, apply this to $T_{x-b}f$ to obtain \eqref{difference}. If $E$ is dense, approximate any $h$ within distance less than one by $h'\in E$ and use \eqref{coarse} with $m=2$. This gives the hypothesis of Lemma \ref{lower}, with $M=5$.
\end{proof}

\begin{lemma}\label{directioninfty}
If $E$ in Lemma \ref{ideal} is unbounded, there are $p\in\M$ and $u\in S$ such that
\[
 p(X)-p(X)\subset\overline E,\qquad
 p(x+u)=p(x)+u\quad(x\in X).
\]
\end{lemma}
\begin{proof}
Let $D=\bigcap_{m\ge1}\overline{\{h/\|h\|:h\in E,\ \|h\|\ge m\}}$, a nonempty compact subset of $S$. For each $u\in D$, choose $h_j\in E$ and positive integers $n_j\to\infty$ with $\|h_j-n_ju\|=o(n_j)$. By \eqref{difference} and \eqref{coarse}, $\|f(n_ju)\|\ge n_j-o(n_j)$ uniformly in $f\in\M$. Put $b_i=f((i+1)u)-f(iu)\in S$. The sum of the midpoints $(b_i+b_{i+1})/2$ for $0\le i\le n_j-2$ differs from $f(n_ju)$ by a vector of norm at most one. Hence
\[
 \sum_{i=0}^{n_j-2}\left(1-\left\|\frac{b_i+b_{i+1}}2\right\|\right)=o(n_j)
\]
uniformly. Under a translation invariant probability measure on the orbit closure of $r$, the terms have equal integrals and are nonnegative. Dividing by $n_j-1$ shows their integral is zero. Strict convexity gives $b_0=b_1$ for every mapping in the support.

This holds for every $u\in D$ and every translate of a mapping in the support. Thus for such a mapping $k$,
\[
 k(x+nu)=k(x)+n(k(x+u)-k(x))
 \qquad(n\ge1).
\]
By comparing the formula for $x$ and for zero using \eqref{coarse} and dividing by $n$, the increment is independent of $x$. Also $k(X)-k(X)\subset\overline E$ by pointwise convergence of translates of $r$. Since $nk(u)=k(nu)\in\overline E$, approximating the vectors $nk(u)$ by points of $E$ gives $k(u)\in D$. The conditions
\[
 k(X)-k(X)\subset\overline E,\quad k(D)\subset D,\quad
 k(x+u)=k(x)+k(u)\ (x\in X,\ u\in D)
\]
therefore define a nonempty closed subsemigroup of $\M$. The first condition is preserved under composition since the composed range is contained in the outer range; the increment condition is preserved since $D$ is mapped into itself. Take an idempotent $p$ there and $u\in p(D)$. Then $p(u)=u$, proving the assertion.
\end{proof}

Fix $u\in S$. The compact subsemigroup $\M_u=\{f\in\M:f(x+u)=f(x)+u\ (x\in X)\}$ contains the identity and is invariant under translations $T_z$. Write $F(v)=\{\varphi\in S_{X^*}:\varphi(v)=1\}$ and put
\[
 K=\{h:\varphi(h)\ge0\text{ for all }\varphi\in F(u)\}.
\]
Its interior consists of vectors for which all the inequalities are strict, by compactness of $F(u)$ (subtracting a small multiple of $u$ if an equality holds shows the converse). We shall need
\begin{equation}\label{cone}
 y-x\in\inte K\quad\Longrightarrow\quad f(y)-f(x)\in K
 \qquad(f\in\M_u).
\end{equation}
In fact, for $v\in S$ one has $\|nv+h\|-n\to\max_{\varphi\in F(v)}\varphi(h)$, by evaluating on $F(v)$ for the lower bound and using cluster points of supporting functionals at $nv+h$ for the upper bound. If $y-x\in\inte K$, then $\|nu+x-y\|<n$ for large $n$. Apply \eqref{coarse} at $x+nu,y$ and evaluate on each element of $F(u)$.

\begin{lemma}\label{limits}
For every $f\in\M_u$, the limits
\[
 f^\pm(x)=\lim_{h\to0,\ h\in\inte K} f(x\pm h)
\]
exist. If for some $\lambda\in F(u)$, $\lambda(f^+(x))=\lambda(f^-(x))$, then $f$ is continuous at $x$.
\end{lemma}
\begin{proof}
\textit{Step 1.} For $\lambda\in F(u)$ the function $t\mapsto\lambda(f(x+tu))$ is nondecreasing by \eqref{cone}. For $h\in\inte K$, compare $x+h$ with $x+tu$ at $t=\frac12\min_{\varphi\in F(u)}\varphi(h)$ and at $t=2\|h\|$. The cone inequalities show that the scalar upper limit exists, and similarly the lower limit. If they are equal, comparison with $x\pm2\|h\|u$ for arbitrary nonzero $h$ proves continuity of $\lambda f$ at $x$.

\smallskip\noindent\textit{Step 2.} For every neighbourhood $P$ of $u$ in $S$, sums of $d$ differences of points of $P$ contain a neighbourhood of zero. Choose two distinct nonantipodal smooth points of $P$. Their tangent hyperplanes are different: parallel supporting functionals would have to be equal up to sign, contrary to strict convexity. Choose a basis $v_1,\dots,v_d$ from the union of their tangent hyperplanes, and denote the corresponding points by $p_i$. The continuous map
\[
 (t_1,\dots,t_d)\longmapsto
 \sum_{i=1}^d\left(\frac{p_i+t_iv_i}{\|p_i+t_iv_i\|}-p_i\right)
\]
has invertible derivative at zero, since each $v_i$ is tangent at $p_i$. By the local consequence of Brouwer's fixed point theorem in Section 1, its image contains a neighbourhood of zero. The normalized points stay in $P$, proving the assertion.

Consequently every null sequence of vectors can be written, term by term, as sums of at most $2d$ terms of the form $\pm\delta$, $\delta=u-v$, $v\in S$, with all terms tending to zero. Indeed, apply the preceding assertion to a decreasing sequence of neighbourhoods of $u$, using it for sufficiently small elements of the null sequence, and omit zero terms. By strict convexity each nonzero $\delta$ lies in $\inte K$. The unit edge from $z+\delta$ to $z+u$ gives
\begin{equation}\label{unitstep}
 \|u-(f(z+\delta)-f(z))\|=1.
\end{equation}
Whenever the scalar increment under $\lambda$ tends to zero along such edges, the vector increment tends to zero: the vectors in \eqref{unitstep} belong to the compact unit sphere, and $u$ is the unique point of it on which $\lambda$ has value one.

\smallskip\noindent\textit{Step 3.} Consider any two sequences in $x+\inte K$ tending to $x$. Connect their corresponding terms by the at most $2d$ steps in Step 2, taking positive steps first. Intermediate points tend to $x$ and stay in $x+\inte K$ (for the negative steps read the path backwards from its endpoint). The scalar values along this path all converge to the upper scalar limit of Step 1. Thus every vector increment tends to zero by \eqref{unitstep}, and the endpoint images approach each other. Taking subsequences and using boundedness from \eqref{coarse} proves existence and uniqueness of the upper vector limit. Reverse the order of the steps for the lower limit. If the two scalar limits agree, the scalar function is continuous at $x$. Now connect $x$ to an arbitrary sequence tending to $x$ by the same bounded number of steps; intermediate points tend to $x$, so the identical argument proves vector continuity.
\end{proof}

\begin{lemma}\label{mix}
For $f\in\M_u$ choose signs $s(x)\in\{+,-\}$ constant on cosets of $\Z u$. Then $H(x)=f^{s(x)}(x)$ preserves unit distance and satisfies $H(x+u)=H(x)+u$.
\end{lemma}
\begin{proof}
The limits in Lemma \ref{limits} respect the increment $u$. For a unit vector $h\ne\pm u$, we show $\|f^\sigma(x)-f^\tau(x+h)\|=1$ for either choice of signs. Equal signs follow by translating the edge by $\pm tu$. For mixed signs, the convex hull of $F(u)\cup F(h)$, and also that of $F(u)\cup(-F(h))$, excludes zero. Otherwise convexity of the two sets and norm one of their members would give a functional norming both $u$ and $-h$, or both $u$ and $h$, respectively, contradicting strict convexity. Strict separation gives $v_1,v_2\in\inte K$ such that every functional of $F(h)$ is positive on $v_1$ and negative on $v_2$. The directional formula preceding \eqref{cone} gives $\|h+tv_1\|>1>\|h+tv_2\|$ for small $t>0$. Choose $w_t\in t[v_1,v_2]\subset\inte K$ with $\|h+w_t\|=1$. Apply \eqref{unit} to $x-w_t/2,x+h+w_t/2$ and take limits. The other mixed case follows by interchanging endpoints and replacing $h$ by $-h$. For $h=\pm u$, the signs are equal and the increment identity applies.
\end{proof}

\begin{lemma}\label{dense}
For every $p\in\M_u$, $p(X)-p(X)$ is dense in $X$.
\end{lemma}
\begin{proof}
\textit{Step 1.} Let $\mu$ be an invariant probability on the orbit closure of $p$. Define $A(x)=\int k(x)\,d\mu(k)$, an ordinary vector-valued integral in finite dimensions. Invariance gives $A(x+y)=A(x)+A(y)$, by the identity $k(x+y)=(T_y k)(x)+k(y)$. Estimate \eqref{coarse} makes the additive mapping bounded near zero and hence linear; scaling yields $\|A\|\le1$. Also $Au=u$. Thus $A^*$ maps the compact convex set $F(u)$ into itself. By the fixed point theorem for continuous mappings of finite-dimensional compact convex sets, there is $\lambda\in F(u)$ with $A^*\lambda=\lambda$.

Choose $a_0\in S$ with $\|a_0-u\|=1$ by connectedness of $S$. Maximize $\lambda(f(a_0))$ over $\M_u$ and fix a maximizer $f$, writing $a=f(a_0)$. For every $k$ in the orbit closure of $p$, $kf\in\M_u$, so $\lambda(k(a))\le\lambda(a)$. Its mean is $\lambda(Aa)=\lambda(a)$. Therefore equality holds on the support of $\mu$. Fixing $k$ in that support and using its invariance under translations, we obtain
\begin{equation}\label{scalar}
 \lambda(k(x+a)-k(x))=\lambda(a)\qquad(x\in X).
\end{equation}

\smallskip\noindent\textit{Step 2.} The mapping $k$ is continuous. Otherwise at some $x$, $\lambda(k^+(x)-k^-(x))>0$ by Lemma \ref{limits} and monotonicity. Apply Lemma \ref{mix}, choosing the upper limit on $x+a+\Z u$ and the lower elsewhere. These cosets are distinct, as $\|a\|=\|a-u\|=1$ implies $a\notin\Z u$. Denote the resulting mapping by $H$. Taking upper limits in \eqref{scalar} gives
\[
 \lambda(H(x+a)-H(x))
 =\lambda(a)+\lambda(k^+(x)-k^-(x))>\lambda(a).
\]
But $y\mapsto H(x+f(y))-H(x)$ belongs to $\M_u$ and has at $a_0$ the displayed scalar value, contradicting maximality.

\smallskip\noindent\textit{Step 3.} The continuous mapping $k$ is onto. For each $z$ the mappings
\[
 S\ni v\longmapsto k(z+(1-t)v)-k(z-tv)\in S,
 \quad 0\le t\le1/2,
\]
give a homotopy to an odd mapping of the sphere into itself. The degree is odd, by the standard degree theorem for odd sphere mappings (see \cite[Proposition 2B.6]{Hatcher}). At $t=0$, subtracting any point $y\in k(z)+\inte B$ instead of $k(z)$ and normalizing radially preserves this degree, by moving the subtracted point along the segment. If $y\notin k(z+B)$, the normalized map would extend continuously over $B$ and have degree zero. Thus $k(z)+\inte B\subset k(z+B)$. Iteration shows $k(X)=X$. Since each $k(x)$ is a pointwise limit of $p(x+z)-p(z)$, we have $X=k(X)\subset\overline{p(X)-p(X)}$.
\end{proof}

\begin{proof}[Proof of Theorem \ref{bounded}]
If there is no mapping with bounded range, $E$ in Lemma \ref{ideal} is unbounded. Lemma \ref{directioninfty} gives $p\in\M_u$ with $p(X)-p(X)\subset\overline E$. Lemma \ref{dense} yields $\overline E=X$, so Lemma \ref{ideal} proves BQ. The converse is immediate since the range of an isometric self-mapping is unbounded.
\end{proof}

\section{Strictly convex three-dimensional spaces}
In this section $X$ is a strictly convex real three-dimensional Banach space. Its equilateral number is four or five; see Sch\"urmann and Swanepoel \cite[Section 2]{SchSwan}. We prove that $e(X)=4$ suffices for BQ. The proof requires a uniform exclusion of an interval of distances between points having the same image, not merely noncoincidence at a single displacement.

\begin{lemma}\label{boundedretract}
If there is a unit distance preserving self-mapping with bounded range, then there is a bounded subset $R$ of $X$ and a unit distance preserving retraction $r:X\to R$ such that, for each $y\in X$, the mapping $T_y:R\to R$ defined by $T_y(z)=r(y+z)$ is a bijection whose inverse also preserves unit distance.
\end{lemma}
\begin{proof}
Let $K$ be the compact closure of the given bounded range. All mappings of $X$ into $K$ preserving unit distance form a nonempty compact semigroup $H$ with continuous right translations. Choose a minimal nonempty compact left ideal $L$ of $H$, and take an idempotent $r\in L$ (a left ideal is a subsemigroup). Set $R=r(X)$; $r$ fixes $R$.

For every $f\in H$, the nonempty compact left ideal $Hfr$ lies in $L$, so $Hfr=L$. Hence some $g\in H$ satisfies $gfr=r$. In particular each $f\in H$ is one-to-one on $R$. To establish the inverse assertion, apply the same conclusion to the element $rf\in H$: choose $g\in H$ with $g(rf)r=r$. Then
\[
 (rgr)(rfr)=rgrfr=r.
\]
On $R$ the two factors are one-to-one mappings into $R$ which preserve unit distance. Since their composition is the identity and the left factor is one-to-one, the composition in the reverse order is also the identity. Therefore $rf|_R$ and its inverse preserve unit distance. Taking $f(x)=r(y+x)$ (whose range lies in $R$) gives the assertion.
\end{proof}

\subsection*{Equilateral completions}
In any strictly convex normed plane, an edge of length one has exactly one equilateral completion on either side, by Lemma \ref{completion}. The distance between the two completions is strictly greater than one: if the edge is $a,b$ and a completion is $c$, then $c-a$ is the midpoint of the distinct vectors $b-a$ and $2c-a-b$, and the former vector is on the unit sphere. Indeed, if $\|2c-a-b\|\le1$, strict convexity would put the midpoint of these distinct vectors in the interior of the ball, a contradiction. Thus four unit equilateral points in $X$ are affinely independent.

For $0<\|a-b\|<2$, the set $(a+S)\cap(b+S)$ is a simple closed curve. To see this, project $B$ along $b-a$ onto a complementary plane. Let $w$ be the length, in the direction of $b-a$, of the parallel chords. The chord endpoints depend continuously on the projected variable (including the boundary by compactness and strict convexity), and $w$ is even and strictly concave on the projected disk. The strict inequality follows by taking midpoints of distinct endpoints, which lie in the interior of $B$. Along each ray from the origin $w$ decreases from two (in norm length) to zero. Thus $w=\|a-b\|$ is the boundary of a strictly convex disk in the projection. The upper endpoints of those chords, translated by $a$, give exactly the intersection, with angular parametrization $\gamma$ satisfying $\gamma(t+\pi)=a+b-\gamma(t)$. When $a,b$ have unit distance, $\|\gamma(t)-\gamma(t+\pi)\|>1$ as above. For any unit triangle $a,b,\gamma(t)$, the two half-arcs from $\gamma(t)$ to $\gamma(t+\pi)$ lie on opposite sides of its plane (use the projected diameter line). The intermediate value theorem then gives a completion on each open side of the plane. No completion is coplanar, since four equilateral points are affinely independent.

We henceforth assume in this subsection that there is no five-point equilateral set. For an ordered unit tetrahedron $T=(p_1,p_2,p_3,p_4)$, an opposite completion at $i$ is a point $y_i$ at distance one from each $p_j$, $j\ne i$, on the opposite side of their plane from $p_i$. Call it short when $\|p_i-y_i\|<1$, and long when $\|p_i-y_i\|>1$. Equality would give five equilateral points. Let $D$ be the set of all differences $p_i-y_i$ for long opposite completions, with every tetrahedron and every index allowed. This set is compact: translate one vertex to zero, use boundedness of all the other vertices and completions, and take limits. Neither a coplanar completion nor a difference of norm one is possible in the limit. Also every such difference has norm strictly less than two. In fact, if $\|p_i-y_i\|=2$, then for each of the three common neighbours $q$ the unit vectors $p_i-q$ and $q-y_i$ have sum of norm two. Strict convexity forces these vectors to coincide, so that $q=(p_i+y_i)/2$. The three distinct neighbours cannot all be that midpoint.

\begin{theorem}\label{annulus}
The set $D$ is nonempty. If $\delta=\min_{d\in D}\|d\|>1$, then
\begin{equation}\label{annulusinc}
 \{h:1\le\|h\|\le1+\delta\}\subset D+S.
\end{equation}
Consequently a unit distance preserving self-mapping $f$ of $X$ satisfies
\[
 1\le\|x-y\|\le1+\delta\quad\Longrightarrow\quad f(x)\ne f(y).
\]
\end{theorem}

The proof will use two lemmas; the first concerns the geometry of short completions and the second explains the degree computation. Let $V$ denote the group consisting of the identity and the three double transpositions of four indices.

\begin{lemma}\label{labels}
The configurations $(T,y_1,y_2,y_3,y_4)$ in which all opposite completions are short can be partitioned into finitely many classes which are open and closed relative to the configuration set. The partition is invariant under translations and is equivariant under permutations of the indices. The induced action of $V$ on the set of classes has no fixed class.
\end{lemma}
\begin{proof}
\textit{Step 1.} For a short opposite completion $x=y_m$, the five points of $T$ and $x$ have diameter one, and their affine dependence can be expressed as equality of two convex combinations with disjoint supports. Applying an affine functional vanishing on the face opposite $p_m$ shows that $p_m$ and $x$ belong to the same side of this equality; otherwise the terms cannot cancel since they are on opposite sides of that plane. Every pair on different sides of the dependence is therefore at distance one.

Any two positive coefficients belonging to opposite sides of the equality have sum less than one. Indeed, choose a norm-one supporting affine functional with values one and zero on their corresponding points. Its values at each of the three other points are strictly between zero and one, since the diameter is one and the ball is strictly convex. If the coefficients at the two selected points are $\alpha$ and $\beta$, the values of the two convex combinations are respectively at least $\alpha$ and at most $1-\beta$. At least one of these bounds is strict, since the combinations cannot both be singletons at distinct points. Thus $\alpha+\beta<1$. This excludes a singleton side and also a two-against-two dependence (consider the largest coefficient on either side). All five points must occur: a dependence with at most four nonzero coefficients would have a singleton side or two against two. Thus there are exactly two points on one side and three on the other.

Solving the affine dependence for $x$, its barycentric coordinates with respect to $T$ are of one of two types.
\begin{enumerate}
\item[(a)] If $x$ is on the two-point side, its other point is $p_m$. Its $m$th coordinate is $-r<0$ and the three others are positive, less than both $1$ and $r$; each pair of positive coordinates has sum greater than one.
\item[(b)] If $x$ is on the three-point side, the two points on the other side are $p_i,p_j$, where $m\notin\{i,j\}$. In the order $i,j,k,l$ the coordinates are
\begin{equation}\label{bary}
 (1+A,1+B,-a,-b),\qquad a+b=1+A+B,
\end{equation}
where $A,B>0$, $a,b>\max(A,B)$ and $a,b<\min(1+A,1+B)$.
\end{enumerate}
For clarity, in case (a) if the two coefficients are $\beta,1-\beta$ and the other three are $\gamma_i$, then each $\gamma_i<\min(\beta,1-\beta)$, and division by $\beta$ gives the assertions. In case (b), each of the three coefficients is smaller than either of the two other coefficients, while the sum of any two of the three is greater than either of the two. Division by the coefficient of $x$ gives precisely \eqref{bary} and its inequalities.

\smallskip\noindent\textit{Step 2.} At most one of the four completions has type (a); the positive index pairs of any two completions of type (b) are identical or disjoint. To see the first assertion, suppose $y_i,y_j$ are both of type (a), and choose an affine functional $h$ with norm-one linear part, $h(p_i)=1$, $h(p_j)=0$. Put $t_k=h(p_k)$ and $t_l=h(p_l)$ for the remaining indices. The inequalities $0<t_k,t_l<1$ and the pair sums in (a), applied to $h(y_j)<1$, give $t_k+t_l<1$. Using $1-h$ and $y_i$ gives the reverse inequality. For the second assertion suppose the positive pairs are $i,j$ and $i,k$. Choose $h(p_j)=1$, $h(p_k)=0$. For the first point $x$, formula \eqref{bary} and $h(x)<1$ give
\[
 1+B+(1+A)t_i-bt_l<1.
\]
As $b<1+A$ and $t_i,t_l>0$, this implies $t_l>t_i$. Using $1-h$ for the other point gives $t_i>t_l$, a contradiction.

\smallskip\noindent\textit{Step 3.} For two points of type (b) with disjoint positive pairs, write their coordinates in the order $i,j,k,l$ as
\[
 x=(1+A,1+B,-a,-b),\qquad
 y=(-c,-d,1+C,1+D).
\]
Put $M=\max((1+C)/a,(1+D)/b)$ and $N=\max((1+A)/c,(1+B)/d)$. Interchanging indices within the two pairs arranges that the first entry realizes each maximum. Since $a<1+A$, $c<1+C$, one has $MN>1$.

Suppose both maxima are at least one. Use a norm-one affine functional $h$ with $h(x)=1$, $h(p_i)=0$; the pair is at distance one, since $i$ is a positive index of $x$. Set $t=h(p_j)$, $s=a h(p_k)+b h(p_l)$ and $q=(1+C)h(p_k)+(1+D)h(p_l)$. All three $h(p_j),h(p_k),h(p_l)$ are strictly between zero and one. Then $q\le Ms$, $1=(1+B)t-s$, and $s<Bt$. The distance between $y$ and $p_j$ is at most one, so $h(y)=q-dt\ge t-1$. Therefore
\[
 dt\le1-t+q\le Bt+(M-1)s\le MBt.
\]
This gives $d\le MB$. Interchanging the two points and their index pairs gives $b\le ND$. Substituting $a+b=1+A+B$, $c+d=1+C+D$, and the formulas for $M,N$, yields
\[
 (a-B)(1+C)\le a(c-D),\qquad
 (c-D)(1+A)\le c(a-B).
\]
The factors $a-B,c-D$ are positive. Multiplication would give $MN\le1$, a contradiction. Since $MN>1$, exactly one of $M,N$ is strictly less than one.

\smallskip\noindent\textit{Step 4.} Record the type at each index, the positive pair for type (b), and for any two disjoint positive pairs record a direction from $x$ to $y$ when $M<1$ and the reverse when $N<1$. These data have only finitely many possible values, are locally constant by the strict inequalities just proved, and are equivariant under permutations. They define the required classes. A fixed class under $V$ would have all four types equal by transitivity, hence all of type (b) by Step 2. Since each index is excluded from its own positive pair, not all pairs can coincide; by Step 2, two disjoint pairs must occur. Choose two completions with such pairs. A double transposition exchanging their indices reverses their recorded direction, contradicting invariance.
\end{proof}

We recall the degree convention used below. Degrees are taken modulo two. For a compact zero set and a subset open and closed relative to it, take an open isolating neighbourhood of that subset and compute the Brouwer degree there. The result is independent of the neighbourhood by excision. For a manifold target, use a chart near the specified value. In a continuous family, if the selected zeros form a relatively open and closed part of a compact total zero set with no boundary zeros, their degree is locally constant. Indeed, at a given parameter choose an isolating neighbourhood with compact closure; compactness of the total zero set ensures that for nearby parameters the selected zeros are inside this neighbourhood and all other zeros are outside it, with no zeros on its boundary.

We also use the following consequence of the product and homotopy properties of degree. In a system $G(z)=0$, $F(z,w)=0$, with dimensions of the two equation blocks equal to the dimensions of $z,w$, respectively, consider a compact relatively open and closed part of the base zero set and a compact relatively open and closed part of simultaneous zeros over it. If the selected fibre degree is constantly $\lambda\in\mathbb F_2$ on that base part, the simultaneous degree is $\lambda$ times the base degree. To verify this, choose relatively compact isolating open sets for the base and simultaneous zeros. The selected fibre degree persists near the base zeros by the preceding compactness argument, including the value zero for an empty selected fibre. Perturb $G$ uniformly on the isolating set to a smooth map with zero a regular value, without changing the simultaneous or base degrees. The finitely many perturbed base zeros in the isolating set have disjoint small neighbourhoods. On each take the homotopy replacing $F(z,w)$ by $F(z_0,w)$, where $z_0$ is that base zero; compactness and isolation allow the neighbourhood to be chosen without boundary zeros. The product rule gives the stated contribution at each zero. Summation proves the assertion. If the fibre degree varies locally constantly on the base, partition the base into its two relatively open and closed subsets and apply the formula separately.

\begin{lemma}\label{weight}
Let $\mathcal T$ be the compact space of positively oriented ordered unit tetrahedra modulo translations. There is a finitely additive $\mathbb F_2$-valued weight $\omega$ on its relatively open and closed subsets, invariant under even permutations, with $\omega(\mathcal T)=1$. For any fixed ordered unit equilateral face, $\omega(A)$ equals the degree of the unit equations for its remaining vertex on the side giving positive orientation, restricted to tetrahedra in $A$.
\end{lemma}
\begin{proof}
Represent a tetrahedron by the matrix $P$ of its three differences from $p_4$ in auxiliary oriented Euclidean coordinates. It has positive determinant, and $\mathcal T$ is a compact zero set in $\mathrm{GL}^+(3)$ of the six edge lengths minus one, denoted by $L(P)$. Compactness within this open set follows from boundedness of the columns and the impossibility of a coplanar unit tetrahedron. For a chosen ordered face let $Q(P)\in\mathrm{SO}(3)$ be the positively oriented orthonormal frame obtained by applying Gram--Schmidt to two edges starting at its first vertex. For a relatively open and closed subset $A\subset\mathcal T$, define $\omega(A)$ as the degree at $(0,Q_0)$ of
\[
 P\longmapsto(L(P),Q(P))\in\R^6\times\mathrm{SO}(3)
\]
on an open isolating neighbourhood of $A$ in $\mathrm{GL}^+(3)$. Its value is independent of $Q_0$, since $\mathrm{SO}(3)$ is connected and the zeros of the length equations remain isolated in $A$. Additivity follows from excision. To change the ordered face, join the two ordered independent pairs of coefficient vectors used in the frame construction by a path of independent pairs. Such a path exists by completing both pairs to positively oriented bases and using connectedness of $\mathrm{GL}^+(3)$. Taking their images by $P$ gives a homotopy of the frame map, without changing the zeros of the length equations. Hence the weight is independent of the chosen face. An even permutation of the vertices induces an invertible change in the matrix variable, preserves positive orientation and permutes the length equations. Modulo two this proves invariance.

For clarity, we give the relation between ordered faces and frames. Modulo translations take the first vertex of a face to be zero. Given an ordered positively oriented orthonormal frame $(e_1,e_2,e_3)$, its second vertex is $e_1/\|e_1\|$; its third vertex is the unique planar unit completion on the positive $e_2$-side of the line $\R e_1$, by strict convexity and Lemma \ref{completion}. This third vertex depends continuously on the frame: for converging frames the vertices are bounded, and any cluster point satisfies the same equations, remains noncollinear and is on the prescribed side. Uniqueness identifies the cluster point. Conversely, Gram--Schmidt recovers the frame from the two edges of each ordered face. Thus the space of ordered unit equilateral faces modulo translations is homeomorphic to $\mathrm{SO}(3)$, in particular compact and path connected. This argument also explains explicitly the possible variation of faces used below.

In these coordinates the two face edges are $(a,0,0)$ and $(b,c,0)$, with $a,c>0$, and the remaining vertex has three free coordinates on its prescribed side. The variables therefore consist of the three frame coordinates, the three face coordinates and the three apex coordinates. The frame equation sets $Q=Q_0$.

The three face equations have a unique solution, by planar strict convexity, and their degree modulo two is one. To see this, put
\[
 \|x\|_s=(1-s)\|x\|+s|x|,\qquad 0\le s\le1,
\]
where $|\cdot|$ is the auxiliary Euclidean norm. Each $\|\cdot\|_s$ is strictly convex: for distinct $\|\cdot\|_s$-unit vectors, equality in the convexity inequality for their midpoint would imply positive proportionality by strict convexity of a summand with positive coefficient, which would force equality of the vectors. The norms are uniformly equivalent to $|\cdot|$. Hence all unit faces and their unit completions with one vertex fixed at zero lie in a common bounded set. A limit of such faces along the deformation cannot be collinear, since three distinct real collinear points cannot be pairwise at distance one. Similarly a limit of unit tetrahedra cannot be coplanar, by the preceding planar strict-convexity argument applied to the limiting norm. The face solutions with positive $a,c$ and the apex solutions on each prescribed side thus stay in compact subsets of their respective open coordinate domains. The unique face varies continuously with $s$, by the same compactness and uniqueness argument just given.

At $s=1$ the Euclidean face solution is simple (the equations may equivalently be squared); the three edge equations in the three face coordinates have nonsingular derivative at the equilateral solution. For an apex on either side, the three squared distance equations have independent gradients, since their differences span the plane of the face and the apex is not in that plane. The Euclidean apex on each side is unique and simple. Homotopy invariance, with the compactness and side exclusions just verified, gives degree one both for the face and for the full set of apex solutions on either prescribed side at $s=0$. Applying the block degree formula first to the frame equation and then to the face equations yields the stated face formula for $A$. Taking $A=\mathcal T$ gives $\omega(\mathcal T)=1$.
\end{proof}

\begin{proof}[Proof of Theorem \ref{annulus}]
\textit{Step 1.} Suppose that $\|h\|\ge1$ and $\|h\|<1+\|d\|$ for every $d\in D$, and assume $h\notin D+S$. We will obtain a contradiction. Fix an index $i$ and an ordered unit equilateral face opposite $i$. Complete it by a vertex $p_i$ on the side giving positive orientation and by a vertex $y_i$ on the other side. For a long pair, write $d=p_i-y_i\in D$. By the assumption on $h$, $\|d-h\|\ne1$. If $A\subset\mathcal T$ is relatively open and closed, consider the six unit equations for $(p_i,y_i)$ with $T\in A$ and $\|d\|>1$. Split these zeros according to the sign of $\|d-h\|-1$. Both sign classes are open and closed in the compact family of zeros. Their degrees are independent of the ordered face. Indeed, as proved in Lemma \ref{weight}, ordered unit faces modulo translations are parametrized continuously and bijectively by the compact path-connected space $\mathrm{SO}(3)$. Along a path of frames, fix the first vertex of the face at zero. Both completions stay in a common bounded set; no limit is coplanar, has $\|d\|=1$, or has $\|d-h\|=1$ for a long pair. Membership in $A$ also persists locally among tetrahedra, since $A$ is relatively open and closed in the compact set $\mathcal T$. Thus the selected zeros form a compact relatively open and closed part of the total zero set along the path, with no boundary zeros on the prescribed sides. The degree convention preceding Lemma \ref{weight} proves constancy along the path.

We claim that both sign degrees are zero. Suppose one has degree one. Let $e=h/|h|$ or $e=-h/|h|$ in auxiliary Euclidean coordinates. Vary the normal $n$ pointing to the positive side of $p_i$ over the closed hemisphere $n\cdot e\ge0$; choose continuous frames there, for example by rotation from $e$ to $n$ through the shorter arc. Normalize the first edge and use the unique planar equilateral completion to obtain a continuous family of ordered faces. The order is chosen so that the apex in slot $i$ on the $n$-side gives positive orientation. Take the first face vertex to be zero. At every simultaneous zero one has $n\cdot d>0$. The variables are the two coordinates of $n$ on the open hemisphere, and the three coordinates of each of $p_i$ and $y_i$, hence eight variables altogether. The first six equations require the distances of $p_i$ and $y_i$ from each of the three face vertices to equal one; the open side conditions select $p_i$ on the $n$-side and $y_i$ on the other. In addition to these six unit equations, restricted to the selected sign class with $T\in A$, impose the two coordinates of the equation in $e^\perp$
\[
 P_e((1-t)d+tn)=0,\qquad 0\le t\le1,
\]
where $P_e$ is the Euclidean orthogonal projection onto $e^\perp$. On the equator $n\cdot e=0$, the scalar product of the left side with $n$ equals $(1-t)n\cdot d+t>0$; hence no zero lies there. The remaining exclusions are uniform for $0\le t\le1$: the face and both completions stay bounded, the signs and the side conditions cannot meet their boundary at a zero, and $T\in A$ selects a relatively open and closed subset. Together with the equator exclusion this gives a compact isolated set of selected zeros in the open eight-dimensional coordinate domain, so homotopy invariance applies. The degree of the eight equations is independent of $t$. At $t=1$, the two projection equations depend on $n$ alone and read $P_e n=0$. On the open hemisphere their sole zero is $n=e$, simple in the coordinates given by projection onto $e^\perp$. The base degree is therefore one. The fibre degree of the six distance equations at this zero, restricted to the selected sign and $T\in A$, is one by the supposition of Step 1 and the independence of the face just proved. The block formula gives $1\cdot1=1$ modulo two. No assertion about the degree of all pairs is needed. At $t=0$ there is consequently a zero with $d$ parallel to $e$. As $n\cdot e>0$ and $n\cdot d>0$, the multiple is positive. This works for each choice of $e$. For the positive direction of $h$, the inequalities $1<\|d\|<2$ and $\|h\|<1+\|d\|$ imply $\|d-h\|<1$; for the negative direction, $\|d-h\|>1$. This contradicts the fixed sign of the selected class and proves the claim.

\smallskip\noindent\textit{Step 2.} For each $T\in\mathcal T$ let $b_i(T)$ be the degree of the short opposite completions at $i$. This is locally constant by compactness and separation of short from long. If $A\subset\{T:b_i(T)=0\}$ is relatively open and closed, the degree of short pairs over the fixed face with $T\in A$ is zero by the block formula. The degree of long pairs is zero by Step 1. On the other hand the sum of the two degrees is $\omega(A)$ by Lemma \ref{weight}, because the full degree of the opposite apex is one. Thus $\omega(A)=0$. Splitting the union of the four sets $\{b_i=0\}$ into disjoint relatively open and closed subsets of these sets, finite additivity gives
\[
 \omega(G)=1,\qquad G=\{T:b_1(T)=b_2(T)=b_3(T)=b_4(T)=1\}.
\]

\smallskip\noindent\textit{Step 3.} Let $\mathcal C$ be the finite set of classes in Lemma \ref{labels}. For $T\in G$ consider the twelve unit equations in the twelve coordinates of the four simultaneous short completions. Define
\[
 \nu:G\longrightarrow\mathbb F_2^{\mathcal C},\qquad
 \nu_C(T)=\deg_2(\text{zeros in class }C),\quad C\in\mathcal C,
\]
where the degree is taken in an isolating neighbourhood and is zero for an empty class fibre. Compactness and the relative open-and-closed partition in Lemma \ref{labels} give local constancy of each coordinate: the selected zeros cannot escape, meet a coplanar face, become long, or change class. By the ordinary product rule in the four independent completion variables, followed by additivity over the classes, $\sum_{C\in\mathcal C}\nu_C(T)=\prod_{i=1}^4 b_i(T)=1$.

The group $V$ acts on $G$ by relabelling the tetrahedra and on $\mathcal C$ by relabelling the short-completion configurations. On $\mathbb F_2^{\mathcal C}$ use the induced coordinate permutation, so $(\sigma a)_C=a_{\sigma^{-1}C}$ for $\sigma\in V$. Since these relabellings permute the completion variables, the unit equations and the selected classes, invariance of degree modulo two under coordinate permutations gives
\[
 \nu(\sigma T)=\sigma\nu(T)\qquad(\sigma\in V,\ T\in G).
\]
No vector with coordinate sum one is fixed by all of $V$: every orbit of classes has even cardinality (two or four), by Lemma \ref{labels}, so the sum of the coordinates of a fixed vector would be zero modulo two. The nonempty level sets of the locally constant function $\nu$ are relatively open and closed in $G$, and hence in $\mathcal T$, since $G$ is itself relatively open and closed. They form a finite partition of $G$ which is equivariant under $V$. Every orbit of these level sets has even cardinality, because a singleton orbit would correspond to a fixed vector. By invariance of $\omega$ the level sets in each orbit have the same weight; their sum is zero in $\mathbb F_2$. Finite additivity therefore gives $\omega(G)=0$, contradicting Step 2.

\smallskip\noindent\textit{Step 4.} We have proved the desired inclusion under the strict inequality in Step 1. In particular, taking $1\le\|h\|\le2$ proves $D\ne\varnothing$ (if $D$ were empty the condition on all its elements would be vacuous). Compactness gives $\delta>1$ and extends the inclusion from $1\le\|h\|<1+\delta$ to the endpoint by closedness of $D+S$.

For $h=y-x$ satisfying \eqref{annulusinc}, write $h=d+s$, $d=p_i-y_i\in D$, $s\in S$. Translate the configuration so that $y_i=x$, hence $p_i=x+d$ is a unit neighbour of $y$. If $f(x)=f(y)$, the images of the three face vertices, $x$, and $p_i$ are pairwise at unit distance, contrary to the assumption that $e(X)=4$. This proves the last assertion.
\end{proof}

\begin{theorem}\label{three}
Every strictly convex three-dimensional Banach space $X$ with $e(X)=4$ has BQ.
\end{theorem}
\begin{proof}
By Theorem \ref{bounded} it suffices to exclude a bounded range. Otherwise choose the retraction in Lemma \ref{boundedretract}. Fix $q\in R$. Every translate $z+R$ contains exactly one point of the fibre $r^{-1}(q)$, namely
\[
 b_z=z+p_z,\qquad p_z=T_z^{-1}(q)\in R.
\]
Put $\varepsilon=\min(1,\delta-1)>0$, with $\delta$ as in Theorem \ref{annulus}. If $\|z-w\|<\varepsilon$, then $z+p_w,w+p_w$ have a common unit neighbour in $X$ since their distance is less than two (the case of coinciding points is immediate). Applying $r$ to that neighbour gives a common unit neighbour of $T_z(p_w)$ and $T_w(p_w)=q=T_z(p_z)$ in $R$. Apply $T_z^{-1}$, which preserves unit distance, to get $\|p_z-p_w\|\le2$. Hence $\|b_z-b_w\|<1+\delta$. Their images both equal $q$, so Theorem \ref{annulus} implies $\|b_z-b_w\|<1$.

On a single fibre the relation of having distance less than one is transitive: two consecutive distances less than one give a third less than two, which must again be less than one by Theorem \ref{annulus}. Subdivide the segment from zero to $z$ into steps less than $\varepsilon$. We obtain $\|b_z-b_0\|<1$ for every $z\in X$, which is impossible since $b_z-z\in R$ and $R$ is bounded.
\end{proof}

\subsection*{The spaces $\ell_p^3$}
In view of the recent work of Ge, Xu and Zhou \cite{GXZ}, the equality $e(\ell_p^3)=4$ for $2\le p\le4$ is already known as a case of their result in all dimensions. The arguments of Swanepoel \cite{SwanKusner} and Xiong \cite{Xiong} show that for $1<p<2$ and $p>4$, respectively, the analogous equality in all dimensions is false. The following proof concerns dimension three; in fact it establishes uniqueness of a unit tetrahedron completion on a prescribed side of its equilateral face. Together with Theorem \ref{three} this gives the BQ conclusion for all $p$ in the stated interval.

\begin{theorem}\label{lp}
Let $1<p<\infty$. Every unit equilateral triangle in $\ell_p^3$ has exactly one unit completion on each side of its plane. In particular, $e(\ell_p^3)=4$ and $\ell_p^3$ has BQ.
\end{theorem}
\begin{proof}
\textit{Step 1. A scalar inequality.}
For $0<r<1$ put $p=1+r$, $c=(3-r)/6$ and $A=c^{-r}-1$. We first show
\begin{equation}\label{scalarc}
 c^p+(1+c)^p<2.
\end{equation}
For $r\ge3/5$ use $t^r\le1+r(t-1)$ to bound the left side by $1+2c+2rc^2<2$, since $c\le2/5$ and $2c=1-r/3$. For $r<3/5$, expand the exponentials $c^r$ and $(1+c)^r$, using $e^s\le1+s+s^2/2$ for $s\le0$ and $r^j\le r^2$ for $j\ge2$ in the positive exponential. This gives the upper bound $1+2c+rf(c)+r^2g(c)$, where
\[
 f(t)=t\log t+(1+t)\log(1+t),\quad
 g(t)=\tfrac12t\log^2 t+(1+t)(t-\log(1+t)).
\]
On $[1/3,1/2]$, $f$ is convex and $c=(1-r)/2+r/3$, so $f(c)<0.262-0.244r$. The first term of $g$ decreases there and the second increases, hence
\[
 g(c)\le\log^2(3)/6+3(1/2-\log(3/2))/2<0.344.
\]
For completeness, the rational bounds used here are
\[
 6931/10000<\log 2<6932/10000,\quad
 10986/10000<\log3<10987/10000.
\]
They follow by summing the first ten terms of $2\sum_{j\ge0} ((t-1)/(t+1))^{2j+1}/(2j+1)$ and bounding its geometric tail for $t=2,3$. Thus $f(c)+rg(c)<0.262+0.100r<1/3$. As $2c=1-r/3$, this proves \eqref{scalarc}.

We claim that
\begin{equation}\label{scalarxy}
 0<x\le y<1,\quad Ax^r+y^r\ge1
 \quad\Longrightarrow\quad (1-x)^p+(1-y)^p-(y-x)^p<1.
\end{equation}
Indeed $y\ge c$ and $x\ge((1-y^r)/A)^{1/r}$. The derivative of the expression on the right, as a function of $x$, is at most $-p(1-y^r)$ by concavity of $t^r$. If $y\ge1/2$, comparison with $x=0$ proves the claim. If $c\le y<1/2$, then
\[
 (1-y)^p-y^p=p\int_y^{1-y}t^r\,dt\le p2^{-r}(1-2y)
\]
by concavity and symmetry of the interval. It suffices to prove
\[
 \frac{(1-y^r)^{1+1/r}}{A^{1/r}(1-2y)}>2^{-r}.
\]
The logarithmic derivative of the left side has the sign of $2y^{1-r}+2ry-1-r$, which increases with $y$ and is positive at $c$. Indeed,
\[
 c^{-r}\ge1+r(\log2+r/3)>1+\frac{r(1+r)}{3-r},
\]
using $\log2>2/3$ and $(1+r)/(3-r)\le(1+2r)/3$. At $y=c$ the required inequality is $(3-r)(2^r-(1-r/3)^r)>2r$. This follows from $2^r\ge1+2r/3+2r^2/9$ and $(1-r/3)^r\le1-r^2/3$. This proves \eqref{scalarxy}.

\smallskip\noindent\textit{Step 2. Independence of the three norming functionals at a tetrahedron vertex.}
Let $0,u,v,w$ form a unit tetrahedron in $\ell_p^3$, where now $r=p-1>0$. For $s\in S$, its norming functional has coordinates $J(s)_i=\sgn(s_i)|s_i|^r$. Here $0<J(s)t<1$ when $s,t$ are two different members of $\{u,v,w\}$, because both $t$ and $s-t$ are unit vectors distinct from $s$. No two of the functionals are proportional by strict convexity. A dependence must have mixed signs, and after relabelling can be written $J(w)=aJ(u)+bJ(v)$, $a,b>0$. Testing on $u,v,w$ shows $a,b<1$ and $a+b>1$.

We show for each coordinate $i$ that
\begin{equation}\label{coordinate}
 |u_i-w_i|^p+|v_i-w_i|^p\le|u_i-v_i|^p+|w_i|^p,
\end{equation}
strictly when $w_i\ne0$. If $w_i$ is between $u_i,v_i$, then the two differences have sum of absolute values $|u_i-v_i|$, giving the assertion. Opposite signs of $u_i,v_i$, including zero, necessarily put $w_i$ between them, since $a,b<1$ and the function $t\mapsto\sgn(t)|t|^r$ is increasing. For like nonzero signs, $|w_i|$ exceeds the smaller magnitude by $a+b>1$. After signs and relabelling, only $0<u_i\le v_i<w_i$ remains. If $r\ge1$, then $w_i^r<u_i^r+v_i^r\le(u_i+v_i)^r$, so the two positive differences $w_i-u_i,w_i-v_i$ sum to less than $w_i$; this yields strictness.

If $0<r<1$, put $m_i=\min(|u_i|,|v_i|)$ when $u_iv_i>0$, and $m_i=0$ otherwise. The coordinate inequality $|u_i|^p+|v_i|^p\le(m_i+|u_i-v_i|)^p+m_i^p$ and Minkowski's inequality give
\[
 2\le (\|m\|_p+1)^p+\|m\|_p^p.
\]
By \eqref{scalarc}, $\|m\|_p>c$. Since $|w_i|\ge(a+b)^{1/r}m_i$, we have $a+b<c^{-r}$. In the remaining coordinate case set $x=u_i/w_i$, $y=v_i/w_i$. Then
\[
 1=(a+b)x^r+b(y^r-x^r)\le Ax^r+y^r.
\]
Apply \eqref{scalarxy} and multiply by $w_i^p$ to get strictness in \eqref{coordinate}. Summation of \eqref{coordinate} gives $2<2$, since at least one $w_i\ne0$. This contradiction proves independence.

\smallskip\noindent\textit{Step 3. Continuation in the exponent.}
Fix a unit triangle in $\ell_p^3$ and translate its first vertex to zero. Vary the exponent $q$ from $p$ to $2$. Keep the plane of the triangle and the ray of its second vertex fixed, normalizing the latter in $\ell_q^3$. Choose the unique planar third vertex on the original side of the line; it varies continuously by compactness and uniqueness. For any completion of this face the three unit equations have invertible derivative with respect to the completion variable by Step 2, applied at that vertex. The functions $\|x\|_q$ are jointly continuously differentiable for $q>1$, $x\ne0$. The implicit function theorem, with the exponent and face vertices as parameters, continues each completion uniquely. All completions stay in a fixed compact ball and none is coplanar (the norms along the compact interval are uniformly equivalent and strictly convex). Each fibre is finite by isolation and compactness. The number of completions on either side is locally constant: the local continuations account for all nearby solutions, since otherwise compactness would give an additional solution converging to one of them. At $q=2$ the number is one on each side, hence the same is true at $q=p$.

If there were five equilateral points, any four would be affinely independent by strict convexity and the planar argument. All coefficients in their affine dependence would therefore be nonzero. Choose two with opposite coefficient signs. Applying an affine functional vanishing on the plane of the other three shows that the chosen two lie on the same side, contrary to uniqueness in Step 3. A unit tetrahedron exists, as shown at the beginning of this section (or by scaling the points $(0,0,0),(1,1,0),(1,0,1),(0,1,1)$). Thus $e(\ell_p^3)=4$, and Theorem \ref{three} applies.
\end{proof}

\section{Strictly convex counterexamples in higher dimensions}
\begin{theorem}\label{analytic}
For each $d\ge4$ and each integer $m$ with $2d\le m\le2^{d-1}+1$, there is a norm on $\R^d$, real analytic off zero and with positively curved unit sphere, and an $m$-point unit equilateral set $P$ such that a unit distance preserving retraction from $\R^d$ onto $P$ exists. Every fibre of this retraction is dense. In particular $e(\R^d)=\chi(\R^d)=m$ for the constructed norm, where $\chi$ denotes the chromatic number of the unit distance graph.
\end{theorem}

The construction is related to the typical-norm results of Alon, Buci\'c and Sauermann \cite{ABS} and of Alon, Buci\'c and Davies \cite{ABD}. In particular, for $m=2d$ the existence of strictly convex counterexamples, without the analytic, curvature and prescribed-fibre requirements, follows from \cite[Theorem 1 and Lemma 8]{ABD} and the acute sets of Gerencs\'er and Harangi \cite{GH}: there is a nonempty open set of norms having a unit $2d$-clique, and a residual set of norms admitting a $2d$-colouring. Strict convexity is itself residual (test strictness uniformly away from proportional unit vectors and approximate a norm by adding a small Euclidean norm). These observations are not claimed as new. Our aim here is to preserve the exact values at prescribed unit vectors while retaining sufficient control of rational linear dependences.

We shall use the following consequence of the matrix avoidance lemma of Alon, Buci\'c and Davies \cite[Lemma 7]{ABD}. If rational row vectors $a_1,\dots,a_s$ span $\Q^r$ and
\begin{equation}\label{partition}
 |I|\le d\,\dim_{\Q}\operatorname{span}_{\Q}\{a_i:i\in I\}
 \qquad(I\subset\{1,\dots,s\}),
\end{equation}
then for arbitrary $\beta_i\in\R$ one can choose $x\in\R^r$ such that
\begin{equation}\label{avoid}
 \dist(a_i^Tx-\beta_i,\Z)\ge\frac1{2d}\qquad(1\le i\le s).
\end{equation}
Indeed, by Edmonds' partition theorem \cite{Edmonds}, partition the rows into $d$ linearly independent families over $\Q$. Complete each to a rational basis of $\Q^r$, attach arbitrary shifts to the additional rows, and multiply all rows by a common denominator. Apply the cited matrix lemma to the resulting $d$ invertible integer matrices and their shifts, and rescale the resulting variable to recover \eqref{avoid}. We use this known result in the proof below.

\begin{lemma}\label{perturb}
Let $D=\{u_1,\dots,u_l\}$ consist of nonzero vectors in $\R^d$, no two parallel, with all $\pm u_i$ vertices of $\conv(\pm D)$. Let $W$ be a countable $\Q$-linear subspace of $\R^d$ containing $D$. There is a norm $N$ on $\R^d$, real analytic off zero and with positively curved unit sphere, such that $N(u_i)=1$ for every $i$ and every finite family of unit vectors $v_1,\dots,v_s$ outside $\pm D$, distinct up to sign, satisfies
\begin{equation}\label{span}
 s\le d\,\dim_{\Q}\operatorname{span}_{\Q}\{v_1+W,\dots,v_s+W\}
 \quad\text{in }\R^d/W.
\end{equation}
\end{lemma}
\begin{proof}
\textit{Step 1. An initial analytic norm.}
Use the Euclidean norm $|\cdot|$ temporarily. Choose linear functionals $b_i$ with $b_i(u_i)=1$ and $|b_i(u_j)|<1$ for $i\ne j$, possible because the prescribed vectors are vertices of the symmetric polytope. Fix $R>\max_i|u_i|$. For a sufficiently large integer $p$, solve
\[
 \sum_i c_i b_i(u_j)^{2p}=1-(|u_j|/R)^{2p}\qquad(1\le j\le l).
\]
The matrix tends to the identity and the right side to the all-ones vector, so all $c_i$ are positive for large $p$. Then
\[
 N_0(x)=\left[(|x|/R)^{2p}+\sum_i c_i b_i(x)^{2p}\right]^{1/(2p)}
\]
is a norm by Minkowski's inequality and $N_0(u_j)=1$. It is real analytic off zero. The Hessian of the expression in brackets is positive definite off zero, due to the Euclidean term. Consequently the Hessian of $N_0$ is positive on the tangent spaces to its level spheres; homogeneity gives $D^2N_0(x)x=0$, so it is positive also on $x^\perp$.

\smallskip\noindent\textit{Step 2. Perturbations preserving the unit values.}
Write $s_i=u_i/|u_i|$ and $D_0(z)=\prod_i(1-\langle z,s_i\rangle^2)$ on the Euclidean sphere. Consider the real Banach space of even power series $H(z)=\sum_{|\alpha|\ \mathrm{even}}h_\alpha z^\alpha$ with norm $\sum_\alpha 2^{|\alpha|}|h_\alpha|<\infty$. They are analytic on the polydisc $|z_j|<2$; their derivatives up to order two on the sphere are bounded by a constant times this norm. For $x\ne0$ put
\begin{equation}\label{normperturb}
 N_H(x)=N_0(x)+|x|D_0(x/|x|)H(x/|x|),\qquad N_H(0)=0.
\end{equation}
On a sufficiently small open ball $\mathcal O$ about zero in this Banach space, the functions $N_H$ are positive off zero, even, homogeneous, and their Hessians remain positive on $x^\perp$ by compactness of the Euclidean sphere. Homogeneity gives the radial kernel; the Hessian is therefore nonnegative in the whole space off zero. Convexity on lines not through zero follows by the Hessian test and on lines through zero by homogeneity and evenness. Thus $N_H$ is a norm, real analytic off zero, with positive principal curvatures of its unit sphere. The prescribed unit values are unchanged.

\smallskip\noindent\textit{Step 3. The rational linear dependence condition.}
We prove that \eqref{span} holds for a residual subset of $\mathcal O$. A violation would give $s>dr$, $w_i\in W$, $a_{ij}\in\Q$, and $y=(y_1,\dots,y_r)\in(\R^d)^r$ with
\begin{equation}\label{bad}
 v_i=w_i+\sum_{j=1}^r a_{ij}y_j,\qquad N_H(v_i)=1\quad(1\le i\le s).
\end{equation}
Choose $y_j$ to lift a rational basis of the span of the cosets; the case $r=0$ is allowed. All the discrete data are countable. For each fixed choice of data, work on the open set $\Omega$ of parameters $y$ where the $v_i$ are nonzero, pairwise nonparallel, and parallel to none of the $u_j$. This includes every violating family because a line through zero has only two unit vectors. Exhaust $\Omega$ by compact sets. The $H$ admitting a solution on one of them form a relatively closed subset of $\mathcal O$ by continuity and compactness.

This subset has empty interior. Fix $H\in\mathcal O$ and vary it by an even real polynomial $P$ of degree at most $2(s-1)$, belonging to a finite-dimensional space $\mathcal P$. At a parameter $y\in\Omega$, let $z_i=v_i/|v_i|$. Evaluation of $P$ at the $z_i$ maps $\mathcal P$ onto $\R^s$, since the polynomials $\prod_{j\ne i}(1-\langle z,z_j\rangle^2)$ vanish at all $z_j$ except $z_i$. The factors $|v_i|D_0(z_i)$ are nonzero. Thus the differential in the polynomial variables of the left side of the equations $N_{H+P}(v_i)=1$ is onto. The solution set in $\Omega\times\mathcal P$ is a smooth submanifold of dimension $dr+\dim\mathcal P-s<\dim\mathcal P$, or is empty. Its projection into $\mathcal P$ has Lebesgue measure zero: countably many compact pieces of local smooth coordinate charts have locally Lipschitz projections from a lower-dimensional Euclidean domain, hence measure zero. Arbitrarily small polynomial perturbations avoid this projection and remain in $\mathcal O$. The claim follows.

The Baire category theorem applied to the countably many systems and compact sets gives a norm satisfying \eqref{span}. The perturbation in \eqref{normperturb} can be chosen arbitrarily small.
\end{proof}

A finite subset $P$ of $\R^d$ is strictly antipodal if for any ordered pair $p,q$ of different points of $P$ a linear functional has its unique maximum at $p$ and its unique minimum at $q$. In this case all the ordered differences of distinct points are distinct exposed vertices of $\conv(P-P)$.

\begin{theorem}\label{prescribed}
Let $d\ge2$ and $P=\{p_0,\dots,p_{m-1}\}\subset\R^d$ be strictly antipodal with $m\ge2d$. Suppose that a $\Q$-linear function $L$ on $\operatorname{span}_{\Q} P$ satisfies $L(p_j)\equiv j/m\pmod{1}$. There is a norm as in Lemma \ref{perturb} for which $P$ is unit equilateral and is the range of a unit distance preserving retraction whose fibres are dense.
\end{theorem}
\begin{proof}
\textit{Step 1. An additive mapping.}
Take one difference per unordered pair for $D$, and put $W=\operatorname{span}_{\Q}P$. The strictly antipodal assumption implies the vertex condition of Lemma \ref{perturb} and excludes parallel members: two different positive multiples cannot both be vertices of a centrally symmetric convex hull. Choose $N$ by Lemma \ref{perturb}, so that $P$ is unit equilateral. We construct an additive mapping $\Phi:\R^d\to\T=\R/\Z$ such that
\begin{equation}\label{phi}
 \Phi|_W=L\pmod{1},\qquad
 \dist(\Phi(v),0)\ge1/m\quad(N(v)=1),
\end{equation}
where $\T$ has its usual quotient metric. On $\pm D$ the prescribed values already satisfy the inequality. For a finite family of the other unit vectors, retain only one representative per sign and express them as in \eqref{bad} using a rational basis of their cosets modulo $W$. Its dimension $r$ is positive by \eqref{span}; their coefficient rows span $\Q^r$ and every subfamily satisfies \eqref{partition}. Apply \eqref{avoid} with $\beta_i=-L(w_i)$, obtaining real values $x_j$ that extend $L$ to $y_j$ and have distance at least $1/(2d)$ from the integers on the finite family. This extension is well defined by independence modulo $W$. Extend arbitrarily by rational linearity to $\R^d$ and reduce modulo one. Since $m\ge2d$, every finite list of conditions in \eqref{phi}, together with all additive equations and prescribed values, is satisfiable. These conditions are closed in the compact product $\T^{\R^d}$, so the finite intersection property yields $\Phi$.

Representing values of $\Phi$ in $[0,1)$, define
\[
 f(x)=p_j\quad\text{if}\quad \Phi(x)\in[j/m,(j+1)/m).
\]
Two values in the same interval have circular distance strictly less than $1/m$. Hence unit neighbours must have distinct images by \eqref{phi}; those images have norm distance one. The prescribed values of $L$ ensure $f(p_j)=p_j$.

\smallskip\noindent\textit{Step 2. Density of the fibres.}
Let $H$ be the closure of the graph of $\Phi$ in $\R^d\times\T$. This is a closed subgroup. The subgroup $K=\{z\in\T:(0,z)\in H\}$ is closed. If $K$ is proper, it is finite, say of order $k$. Every cluster value of $\Phi(x)$ as $x\to0$ is in $K$, whence $k\Phi$ is continuous at zero by compactness of $\T$, and everywhere by additivity. A continuous character of $\R^d$ is a real linear functional modulo one: lift it continuously to $\R$ with value zero at zero, using simple connectedness, and note that the defect of additivity is a continuous integer-valued function on $\R^{2d}$ vanishing at zero. Thus $\Phi$ differs from a real linear functional divided by $k$, modulo one, by a homomorphism into the $k$-torsion subgroup. This difference vanishes since $x=k(x/k)$ for all $x$. A real linear functional has a unit vector in its kernel when $d\ge2$, contradicting \eqref{phi}. Thus $K=\T$, and consequently $H=\R^d\times\T$. Every open ball times the interior of each interval defining $f$ meets the graph of $\Phi$, so each fibre of $f$ is dense.
\end{proof}

\begin{proof}[Proof of Theorem \ref{analytic}]
Gerencs\'er and Harangi \cite{GH} constructed $2^{d-1}+1$ points of $\R^d$ every three of which form an acute Euclidean triangle. Any $m$ of these are strictly antipodal: the linear functional $x\mapsto\langle p-q,x\rangle$ has strict extrema at the corresponding $p,q$ by acuteness. This property is open under perturbation of a finite set (retain one exposing functional for each pair and use its strict inequalities). In coordinates $(x,z)\in\R^{d-1}\times\R$, choose a large integer $T>0$ and add a number in $[0,1/T)$ to the last coordinate of $p_j$ so that the new last coordinate satisfies $Tz\equiv j/m\pmod1$. Strict antipodality persists. Restrict the real linear functional $(x,z)\mapsto Tz$ to the rational span of the perturbed points and apply Theorem \ref{prescribed}. The $m$ equilateral points and the colouring by the $m$ fibres imply $m\le e(X)\le\chi(X)\le m$. Strict convexity excludes a one-dimensional $M$-summand, whereas the mapping onto $P$ is not an isometry. Moreover, the norm is simultaneously uniformly convex and uniformly smooth, since strict convexity and continuous differentiability of the norm off zero imply these properties in finite dimensions. Thus even their conjunction does not imply BQ in dimensions $d\ge4$.
\end{proof}

\section*{A remaining question}
The two-dimensional classification is complete. In dimension three it is still natural to ask whether absence of an isometric one-dimensional $M$-summand suffices for BQ. For strictly convex spaces the remaining case is $e(X)=5$, by Theorem \ref{three}. Theorem \ref{bounded} reduces this case to the nonexistence of a bounded range unit distance preserving self-mapping. Our degree argument for Theorem \ref{annulus} uses exclusion of five equilateral points, and does not settle this case. In higher dimensions Theorem \ref{analytic} shows that the condition on summands alone cannot provide a classification.

\section*{Disclosure}
OpenAI's ChatGPT assisted in developing parts of the mathematical proofs, revising the manuscript, and checking the proofs. The mathematical results are presented with theoretical proofs; no numerical computation is used as a proof. See also the Methodology in Section 1.

\end{document}